\documentclass{amsart}
\usepackage{amssymb,mathtools,mathrsfs}
\usepackage{microtype}
\usepackage[hidelinks]{hyperref}
\hypersetup{pdftitle={Thompson Isometries of State Slices in Finite Factors and B(H)},pdfauthor={Osamu Hatori}}
\allowdisplaybreaks[1]
\newtheorem{theorem}{Theorem}[section]
\newtheorem{lemma}[theorem]{Lemma}
\newtheorem{proposition}[theorem]{Proposition}
\newtheorem{corollary}[theorem]{Corollary}
\theoremstyle{definition}
\newtheorem{definition}[theorem]{Definition}
\theoremstyle{remark}
\newtheorem{remark}[theorem]{Remark}
\numberwithin{equation}{section}
\newcommand{\M}{\mathcal M}
\newcommand{\R}{\mathbb R}
\newcommand{\C}{\mathbb C}
\newcommand{\dT}{d_{\mathrm T}}
\newcommand{\norm}[1]{\lVert#1\rVert}
\newcommand{\D}{D_\varphi}
\newcommand{\BB}{\mathscr B}
\newcommand{\PP}{\mathscr P}
\newcommand{\RR}{\mathscr R}
\newcommand{\sa}{\mathrm{sa}}
\newcommand{\supp}{\operatorname{s}}
\newcommand{\conv}{\operatorname{conv}}
\newcommand{\id}{\operatorname{id}}
\newcommand{\Tr}{\operatorname{Tr}}
\newcommand{\ran}{\operatorname{Ran}}
\newcommand{\BH}{B(H)}
\newcommand{\N}{\mathcal N}
\newcommand{\dH}{d_{\mathrm H}}

\title[Thompson isometries of state slices]
{Thompson Isometries of State Slices in Finite Factors and \(B(H)\)}
\author{Osamu Hatori}
\address{Niigata University, 8050 Ikarashi 2-no-cho, Niigata City 950-2081, Japan}
\email{oppekepenguin@gmail.com}
\date{}
\begin{document}
\begin{abstract}
Let a state slice consist of the positive invertible elements of state
value one. For nonscalar finite factors with normalized faithful
normal traces, every surjective Thompson isometry between these slices
extends to a unique Jordan *-isomorphism. For faithful normal states
on the algebra of all bounded operators on a Hilbert space of dimension
at least two, the extension is a Jordan *-automorphism followed by a
congruence transformation. The congruence is implemented by the positive
square root of the image of the identity, and the Jordan *-automorphism
is unique. In both cases, the extension to the positive invertible cone is unique
among all distance-preserving extensions, without assuming surjectivity
of a competing extension.
We recover the directed order gauge from Busemann functions.
Least partners recover all projection functions for bounded invertible
densities with respect to normalized traces; minimal elements recover
a sufficient rank-one family for trace-class densities not assumed
to have a bounded inverse. We also give the matrix classification and a nonunital example.
\end{abstract}
\maketitle

\section{Introduction and the main results}\label{sec:introduction}
All von Neumann algebras in this paper are complex.
For such an algebra \(\M\), write
\[
 \M_+^\circ=\{a\in\M:a\ge0,\ a\text{ is invertible}\}.
\]
We write \(a>0\) for membership in this cone. All elements in the
domains below are bounded. For \(a,c\in\M_+^\circ\), define the
directed order gauge by
\[
 M_\M(a/c)=\inf\{\lambda>0:a\le\lambda c\}.
\]
Thus the gauge compares \(a\) with positive scalar multiples of \(c\)
in the operator order. We write \(M(a/c)\) when the algebra is fixed.
The Thompson metric is
\[
 \dT(a,c)=\log\max\{M_\M(a/c),M_\M(c/a)\}.
\]
For a faithful normal state \(\varphi\), define the state slice
\[
 D_\varphi(\M)=\{x\in\M_+^\circ:\varphi(x)=1\}.
\]
It carries the restriction of \(\dT\). We omit the algebra from the
notation when it is fixed. A Jordan \(*\)-isomorphism is a
complex-linear bijection which preserves the involution and squares.

Moln\'ar and Timmermann \cite{MT} studied isometries of quantum
states and positive trace-class operators for the trace-norm and Bures
distances. Here the metric is the Thompson metric, and the domain
consists of positive invertible elements. In infinite-dimensional
\(B(H)\), no positive invertible element is trace class. Thus a
faithful normal state defines a slice of bounded operators, rather
than a trace-one subset of the positive invertible cone.

Hatori and Moln\'ar \cite[Theorem~9]{HM} classified surjective
Thompson isometries between whole positive invertible cones of unital
\(C^*\)-algebras. Their theorem cannot be applied directly to a map
on a state slice. We first prove gauge preservation and construct a
surjective isometric extension. We apply the classification only then.

In the cases considered here, the metric structure of a state slice
determines the directed order gauges and the extension of each
surjective isometry to the whole positive invertible cone. For finite
factors, it determines the ambient algebra up to Jordan
\(*\)-isomorphism, and every surjective slice isometry is affine.
The extension is unique even among distance-preserving extensions
that are not assumed to be surjective. The reason is that distances
to the points of a state slice separate points of the cone
(Lemma~\ref{lem:distance-separation}).

Our first result treats matrix factors and type \(\mathrm{II}_1\)
factors together. No separability assumption is imposed on the latter.
\begin{theorem}\label{thm:finite}
Let \(\M,\N\) be finite factors different from \(\C\), with
normalized faithful normal traces \(\tau,\sigma\). If
\(f:D_\tau(\M)\to D_\sigma(\N)\) is a surjective Thompson
isometry, then
\[
 M_\N(f(x)/f(y))=M_\M(x/y)\qquad(x,y\in D_\tau(\M)).
\]
Its homogeneous extension
\begin{equation}\label{eq:finite-extension}
 F(a)=\tau(a)f\!\left(\frac a{\tau(a)}\right),\qquad a\in\M_+^\circ,
\end{equation}
is the restriction of a unique Jordan \(*\)-isomorphism
\(J:\M\to\N\). In particular, \(\sigma\circ J=\tau\),
\(f(1)=1\), and \(f\) is affine. The map \(F\) is a surjective
Thompson isometry and is the only distance-preserving extension of
\(f\) to \(\M_+^\circ\to\N_+^\circ\). Surjectivity is not
assumed for competing extensions.
\end{theorem}

For a faithful normal state \(\varphi\) on \(B(H)\), we write
\[
 D_\varphi=D_\varphi(B(H))
 =\{x\in B(H):x>0,\ \varphi(x)=1\}.
\]

For state slices on \(B(H)\), the extension may involve a congruence
transformation \(x\mapsto b^{1/2}xb^{1/2}\), where \(b>0\).
\begin{theorem}\label{thm:bh}
Let \(H\) be a separable complex Hilbert space with \(\dim H\ge2\).
Let \(\varphi,\psi\) be faithful normal states on \(B(H)\), and let
\(f:D_\varphi\to D_\psi\) be a surjective Thompson isometry.
Then
\[
 M(f(x)/f(y))=M(x/y)\qquad(x,y\in D_\varphi).
\]
The map
\begin{equation}\label{eq:bh-extension}
 F(a)=\varphi(a)f\!\left(\frac a{\varphi(a)}\right),
 \qquad a\in B(H)_+^\circ,
\end{equation}
is a surjective Thompson isometry, and \(\psi(F(a))=\varphi(a)\).
It is the only distance-preserving extension of \(f\) to the whole
cone, without a surjectivity assumption on competing extensions.
Put \(b=f(I)\). There is a unique Jordan \(*\)-automorphism
\(J\) of \(B(H)\) such that
\begin{equation}\label{eq:bh-jordan}
 F(a)=b^{1/2}J(a)b^{1/2}\qquad(a>0).
\end{equation}
It satisfies
\begin{equation}\label{eq:state-condition}
 \psi(b^{1/2}J(x)b^{1/2})=\varphi(x)\qquad(x\in B(H)).
\end{equation}
In particular, \(f\) is affine.
Conversely, any \(b>0\) and Jordan \(*\)-automorphism \(J\)
satisfying \eqref{eq:state-condition} give a surjective Thompson
isometry of the slices by restricting \eqref{eq:bh-jordan}.
\end{theorem}

Let \(\Tr\) denote the usual trace on trace-class operators.
A faithful normal state \(\varphi\) on \(B(H)\) has the form
\[
 \varphi(x)=\Tr(Rx)\qquad(x\in B(H)),
\]
where \(R\) is positive, injective and trace class, with \(\Tr R=1\).
The operator \(R\) is uniquely determined by \(\varphi\) and is called
its density operator. The existence of such a state forces separability, since a
trace-class operator has separable range. No bounded inverse for
\(R\) is assumed. Theorem~\ref{thm:bh} includes nontracial states
in finite dimension as well as faithful normal states in infinite
dimension. Theorem~\ref{thm:finite} also includes type
\(\mathrm{II}_1\) factors. We do not assert the corresponding
result for arbitrary faithful normal states on all finite factors.

The proof has a common part and two recognition arguments.
Sections~\ref{sec:preliminaries}--\ref{sec:projections} establish
the bidual representation, separation lemma and partner relation.
We recall Walsh's general facts about almost-geodesic nets
\cite[Section~2]{Walsh}, with proofs for completeness, and establish
the bidual representation needed for state slices. We do not use a
classification of a horofunction boundary.
In this paper, a Busemann function means the normalized function
representing a Busemann point in the sense of
\cite[Section~2.4]{Walsh}.
We introduce a partner relation between Busemann functions in
Definition~\ref{def:partner}.

For a nonzero proper projection \(p\), the collapse paths give the
Busemann function \(\eta_p(x)=\log\norm{pxp}\).
In Section~\ref{sec:finite}, we consider states of the form
\[
 \varphi(x)=\tau(wx)\quad(x\in\M),\qquad
 w\in\M_+^\circ,\quad\tau(w)=1,
\]
where \(\tau\) is the normalized faithful normal trace on the finite
factor \(\M\). Thus \(w\) is a bounded invertible density of
\(\varphi\) with respect to \(\tau\). Taking the least partner twice
recovers all these functions. In Lemma~\ref{lem:elimination}, the
invertibility of \(w\) is used to show that the terms \(B\) and \(D\)
in the bidual representations of a partner pair are zero. In
Section~\ref{sec:bh}, the density may have no bounded inverse.
There we retain the singular terms and recover, as minimal elements,
the functions \(\eta_{p_v}\) with \(0\ne v\in\ran R\).
Here \(p_v\) denotes the orthogonal projection onto \(\mathbb C v\).
The density of \(\ran R\) suffices to recover the gauge.

Section~\ref{sec:recovery} changes the base point by congruence;
we do not assume that an isometry fixes the identity.
Section~\ref{sec:extension} gives one extension and uniqueness
argument for both cases. Only after that argument do we apply
\cite[Theorem~9]{HM}. Positive homogeneity removes the inverse
term. For normalized traces, trace preservation also removes the
congruence factor. Section~\ref{sec:consequences} gives the matrix
formulas, a nonunital example, and a corollary for finite-factor
states with bounded invertible densities.

The case \(\M=\C1\) must be excluded from uniqueness. Its state slice is
\(\{1\}\), and both \(t\mapsto t\) and \(t\mapsto t^{-1}\)
extend its identity isometrically to \((0,\infty)\).

\section{The metric and the bidual}\label{sec:preliminaries}
In this section and Sections~\ref{sec:busemann} and
\ref{sec:projections}, let \(\M\ne\C1\) be a von Neumann algebra
with a faithful normal state \(\varphi\). Put \(\D=D_\varphi(\M)\).
We suppress the algebra subscript in \(M(a/c)\), and use \(1\)
and \(I\) for the identity. There is a nonzero proper projection:
a spectral cut between two spectral values of a nonscalar selfadjoint
element supplies one. No trace assumption is made in these sections.

If \(a>0\), then \(a\ge m1\) for some \(m>0\). In particular,
\(\varphi(a)\ge m>0\), so \(a/\varphi(a)\in\D\). For any
nonzero projection \(p\), we have \(pap\ge mp\) and
\(\norm{pap}\ge m\). The cone is convex, since convex
combinations of its elements retain a strictly positive lower
bound. A state slice is therefore convex as well.

The cone spans \(\M_{\sa}\) over \(\R\), since each \(h=h^*\)
can be written as \((h+\lambda1)-\lambda1\) for
\(\lambda>\norm h\). Taking real and imaginary parts shows that
the cone spans \(\M\) over \(\C\). We will use this observation to
extend identities between linear maps from the cone to the algebra.

\begin{lemma}\label{lem:metric}
For positive invertible \(a,b\),
\begin{equation}\label{eq:gauge}
 M(a/b)=\norm{b^{-1/2}ab^{-1/2}}
       =\norm{a^{1/2}b^{-1}a^{1/2}}.
\end{equation}
For \(s,t>0\),
\[
 M(sa/tb)=\frac{s}{t}M(a/b).
\]
Congruence by an invertible element preserves both gauges and
\(\dT\). The function \(\dT\) is a metric. The cone \(\M_+^\circ\)
and the slice \(\D\) are complete for this metric.
\end{lemma}
\begin{proof}
The inequality \(a\le\lambda b\) is equivalent to
\(b^{-1/2}ab^{-1/2}\le\lambda1\). This proves the first equality in
\eqref{eq:gauge}. The second follows from
\(\norm{v^*v}=\norm{vv^*}\), with \(v=b^{-1/2}a^{1/2}\).
Scaling gives the next formula. Congruence and its inverse preserve
order, so they preserve the gauges.

For \(r\ge0\), the condition \(\dT(a,b)\le r\) is equivalent to
\begin{equation}\label{eq:order-ball}
 e^{-r}b\le a\le e^r b.
\end{equation}
Symmetry and definiteness follow. The triangle inequality follows by
combining two pairs of inequalities of the form
\eqref{eq:order-ball}.

Let \((x_i)\) be a Thompson-Cauchy net. A tail lies in
\([ca,Ca]\) for some \(a>0\) and constants \(0<c<C\).
On this tail, \(\norm{x_i}\) is bounded and \(x_i\ge m1\) for some
\(m>0\). If \(\dT(x_i,x_j)\le r\), then
\[
 -(e^r-1)x_j\le x_i-x_j\le(e^r-1)x_j.
\]
Thus the net is norm Cauchy. Its norm limit \(x\) satisfies \(x\ge m1\).
Conversely, for a sufficiently small \(\delta>0\), the inequality
\(\norm{x_i-x}\le\delta\) and \(x\ge m1\) give
\[
 (1-\delta/m)x\le x_i\le(1+\delta/m)x.
\]
Hence \(x_i\to x\) in Thompson distance. This proves completeness of
the cone. If \(x_i\in\D\), norm continuity gives \(\varphi(x)=1\).
The slice is therefore complete.
\end{proof}

We use \(\M^{**}\) for the bidual of \(\M\) as a \(C^*\)-algebra.
It is not identified with \(\M\). Let
\[
 \iota:\M\longrightarrow\M^{**}
\]
be the canonical embedding. The identity representation of \(\M\)
has a normal extension
\[
 \pi:\M^{**}\longrightarrow\M,\qquad \pi\iota=\id_\M.
\]
This is a surjective unital \(*\)-homomorphism. These are the standard
enveloping von Neumann algebra properties of a \(C^*\)-bidual; see
\cite[Chapter~III, Section~2]{Takesaki}. We do not assume that \(\iota\)
is normal.

Write \(\M^*\) for the Banach dual and \(\M_*\) for the
predual, viewed as the subspace of normal functionals in \(\M^*\).
Every \(\omega\in\M^*\) has a canonical normal extension
\(\widehat\omega\) to \(\M^{**}\). For normal functionals we have
\begin{equation}\label{eq:normal-extension}
 \widehat\omega=\omega\circ\pi\qquad(\omega\in\M_*).
\end{equation}
Indeed, the right hand side is normal and agrees with \(\omega\) on
\(\iota(\M)\), which is weak* dense in \(\M^{**}\). Uniqueness of the
normal extension proves the equality. We usually omit \(\iota\) and
the hat, but not when the distinction is needed.

Let \(S(\M)\) be the set of all states on \(\M\).
We equip \(S(\M)\) with the topology \(\sigma(\M^*,\M)\).
This space is compact. The topology used for
bidual limits is \(\sigma(\M^{**},\M^*)\). In particular, these limits
are evaluated against all states of \(\M\), including singular states.
For a positive element \(T\) of a von Neumann algebra, \(\supp(T)\)
denotes its support projection.

\section{Almost-geodesic nets and bidual limits}\label{sec:busemann}
We recall some facts about almost-geodesic nets from
\cite[Section~2]{Walsh}. We include proofs for completeness.
We then give the bidual formulation needed for state slices.
Let \((X,d)\) be a metric space with base point \(o\). For \(z\in X\),
define the normalized distance function \(h_z\) by
\[
 h_z(x)=d(x,z)-d(o,z)\qquad(x\in X).
\]
Thus \(h_z(o)=0\).
We use pointwise convergence of these functions. Since they are
\(1\)-Lipschitz, pointwise convergence is equivalent to uniform
convergence on compact subsets.

\begin{definition}
A net \((z_i)\) is almost geodesic if, for every \(\varepsilon>0\),
\[
 d(o,z_j)\ge d(o,z_i)+d(z_i,z_j)-\varepsilon
\]
whenever \(i\le j\) are sufficiently large. A Busemann function at
\(o\) is a function \(h\) which is a pointwise limit of \(h_{z_i}\)
along an almost-geodesic net and is not equal to \(h_z\) for any
\(z\in X\). We denote the set
of these functions by \(\BB_o(X)\).
\end{definition}

The existence of Busemann functions on the state slices considered here
is proved in Lemma~\ref{lem:collapse}.

The next lemma follows from
\cite[Propositions~2.3 and~2.5, Lemmas~2.4 and~2.7]{Walsh}.
We give a direct proof.

\begin{lemma}\label{lem:almost}
Suppose that \(X\) is complete, and let \((z_i)\) be an almost-geodesic
net. Then the normalized distance functions \(h_{z_i}\) converge
pointwise to a function \(h\). If \(h\in\BB_o(X)\),
then, with \(r_i=d(o,z_i)\),
\[
 r_i\longrightarrow\infty,\qquad h(z_i)+r_i\longrightarrow0.
\]
In particular, every Busemann function is unbounded below.
\end{lemma}
\begin{proof}
The triangle inequality and the almost-geodesic condition give
\[
 h_{z_j}(x)\le h_{z_i}(x)+\varepsilon
\]
for sufficiently large \(i\le j\), uniformly in \(x\).
For each fixed \(x\), these numbers lie in
\([-d(o,x),d(o,x)]\). A bounded real net with this almost-decreasing
property converges: a tail term within \(\varepsilon\) of the lower
limit bounds all later terms by that lower limit plus \(2\varepsilon\).
This proves existence of \(h\).

The almost-geodesic condition implies that, for every \(\varepsilon>0\),
there is an index \(i_0\) such that
\[
 r_j\ge r_i-\varepsilon\qquad(i_0\le i\le j).
\]
Put \(L=\limsup_i r_i\in[0,\infty]\).
Suppose first that \(L<\infty\), and fix \(\varepsilon>0\).
Choose \(i_0\) as above. By the definition of the upper limit,
there is an \(i\ge i_0\) with \(r_i>L-\varepsilon\).
For every \(j\ge i\), we then have
\[
 r_j\ge r_i-\varepsilon>L-2\varepsilon.
\]
Hence \(\liminf_j r_j\ge L-2\varepsilon\).
Letting \(\varepsilon\downarrow0\) gives
\(\liminf_j r_j\ge L=\limsup_j r_j\), so \(r_i\to L\).
If \(L=\infty\), choose \(i_0\) for \(\varepsilon=1\).
For each \(M>0\), the definition of the upper limit gives
an \(i\ge i_0\) with \(r_i>M+1\). Then
\(r_j\ge r_i-1>M\) for every \(j\ge i\).
Thus \(r_i\to\infty\) in this case.
These arguments use only the directed order on the index set.
Therefore \((r_i)\) has a limit in \([0,\infty]\).

If that limit is finite, the defining
inequality implies \(d(z_i,z_j)\to0\) for comparable sufficiently
large indices. Given any two large indices, choose a common upper
bound. The triangle inequality then shows that \((z_i)\) is Cauchy.
It converges to a point \(z\in X\), and \(h=h_z\). Thus a Busemann
function requires \(r_i\to\infty\).

For all \(i\), the triangle inequality gives \(h(z_i)\ge-r_i\).
Given \(\varepsilon>0\), fix a sufficiently large \(i\) and let
\(j\ge i\) tend along the tail in the almost-geodesic inequality.
This gives \(h(z_i)\le-r_i+\varepsilon\). The asserted limit follows.
\end{proof}

The convergence and upper semicontinuity assertions in the next lemma
are operator-algebraic forms of \cite[Lemma~2.4]{Walsh}.
We also record the order comparison \eqref{eq:normal-lift} between
the bidual limit and the canonical image of its normal part.

\begin{lemma}\label{lem:order-limit}
Let \((T_i)_{i\in I}\) be a net of positive contractions in \(\M\).
Suppose that, for every \(\varepsilon>0\), there is an index
\(i_\varepsilon\in I\) such that
\[
 T_j\le e^\varepsilon T_i
 \qquad(i_\varepsilon\le i\le j).
\] Then there is a positive contraction
\(T\in\M^{**}\) such that \(T_i\to T\) in
\(\sigma(\M^{**},\M^*)\). The function \(\omega\mapsto\omega(T)\)
on \(S(\M)\) is upper semicontinuous. For every \(x\in\M_+^\circ\),
\begin{equation}\label{eq:norm-limit}
 \norm{x^{1/2}T_i x^{1/2}}
 \longrightarrow\norm{x^{1/2}T x^{1/2}}.
\end{equation}
Moreover,
\begin{equation}\label{eq:normal-lift}
 T\ge\iota(\pi(T)).
\end{equation}
\end{lemma}
\begin{proof}
For each state \(\omega\), we have \(0\le\omega(T_i)\le1\) and
\[
 \omega(T_j)\le\omega(T_i)+(e^\varepsilon-1)
 \qquad(i_\varepsilon\le i\le j).
\]
Thus the bounded real net \(\omega(T_i)\) is almost decreasing and
converges. Every bounded linear functional on \(\M\) is a complex
linear combination of states. Indeed, write it as \(f_1+if_2\), with
\(f_1,f_2\) self-adjoint, and apply the Jordan decomposition to each
\(f_k\). Every nonzero positive functional is a positive scalar
multiple of a state. Hence \(f(T_i)\) converges for every
\(f\in\M^*\). Define
\[
 T(f)=\lim_i f(T_i)\qquad(f\in\M^*).
\]
This is linear, and \(|T(f)|\le\norm{f}\), since \(\norm{T_i}\le1\).
It therefore defines an element \(T\in\M^{**}\), and
\(T_i\to T\) in \(\sigma(\M^{**},\M^*)\). For each positive
\(f\in\M^*\), we have \(0\le T(f)\le f(1)\), so \(0\le T\le1\).

Fix \(\varepsilon>0\). Passing to the limit in \(j\) gives
\begin{equation}\label{eq:limit-order}
 T\le e^\varepsilon T_i
 \quad\text{for all sufficiently large }i.
\end{equation}
If \(\omega_\alpha\to\omega\) in \(S(\M)\), this implies
\[
 \limsup_\alpha\omega_\alpha(T)\le e^\varepsilon\omega(T_i).
\]
Let \(i\) tend to its limit, and then let \(\varepsilon\downarrow0\).
This proves upper semicontinuity.

Here is a direct compactness argument for the norm limit.
Put \(U_i=x^{1/2}T_i x^{1/2}\) and \(U=x^{1/2}Tx^{1/2}\).
Multiplication on either side by a fixed element of \(\M^{**}\)
is weak* continuous. Hence \(U_i\to U\) in
\(\sigma(\M^{**},\M^*)\).
The norm on the dual space \(\M^{**}=(\M^*)^*\) is weak* lower
semicontinuous, so
\[
 \norm{U}\le\liminf_i\norm{U_i}.
\]
Indeed, for every \(f\in\M^*\) with \(\norm f\le1\), weak*
convergence gives
\[
 |U(f)|=\lim_i|U_i(f)|\le\liminf_i\norm{U_i}.
\]
Taking the supremum over these \(f\) proves the inequality.
Put \(L=\limsup_i\norm{U_i}\). Choose a subnet along which the
norms tend to \(L\), and, for each term of this subnet, choose a state
\(\omega_i\in S(\M)\) with \(\omega_i(U_i)=\norm{U_i}\).
Here we use all states, not only normal states. By weak* compactness
of \(S(\M)\), pass to a further subnet with
\(\omega_i\to\omega\) in \(\sigma(\M^*,\M)\).
We keep the notation \(i\) for the subnet indices.
First fix \(\varepsilon>0\), and then fix \(j\ge i_\varepsilon\).
The subnet is eventually beyond \(j\), so
\[
 \norm{U_i}=\omega_i(U_i)\le e^\varepsilon\omega_i(U_j)
\]
eventually. Since \(U_j\in\M\) is fixed, passage to the subnet
limit gives
\[
 L\le e^\varepsilon\omega(U_j).
\]
This holds for every \(j\ge i_\varepsilon\). Now let \(j\) tend
along the original net, keeping \(\varepsilon\) and \(\omega\) fixed.
The pointwise convergence gives \(L\le e^\varepsilon\omega(U)\).
Finally let \(\varepsilon\downarrow0\). We obtain
\(L\le\omega(U)\le\norm{U}\).
This proves \eqref{eq:norm-limit}. The case \(x=1\) is included.

Apply \(\pi\) to \eqref{eq:limit-order}. Since \(\pi(T_i)=T_i\),
\(\pi(T)\le e^\varepsilon T_i\) in \(\M\). Regard this as an
inequality in \(\M^{**}\) and take the weak* limit in \(i\). Then
\[
 \iota(\pi(T))\le e^\varepsilon T.
\]
Letting \(\varepsilon\downarrow0\) proves \eqref{eq:normal-lift}.
This step does not require \(\iota\) to be normal.
\end{proof}

For \(0\le T\in\M^{**}\) and \(x\in\M_+^\circ\), put
\[
 q_T(x)=\norm{x^{1/2}Tx^{1/2}}
       =\norm{T^{1/2}xT^{1/2}}.
\]
The equality follows from the \(C^*\)-identity. We set \(q_0=0\).
All products and norms involving \(T\) are taken in \(\M^{**}\).

Walsh \cite[Proposition~10.1]{Walsh} describes the Busemann points
of a complete Thompson cone in terms of Funk and reverse-Funk limits
and their maxima. The next proposition gives the bidual representation
needed here, including the condition \(\pi(B)=0\) imposed by the
state slice. We prove this representation directly.

\begin{proposition}\label{prop:representation}
Let \(h\in\BB_1(\D)\). There are positive contractions
\(A,B\in\M^{**}\) such that
\begin{gather}
 e^{h(x)}=\max\{q_A(x),q_B(x^{-1})\}\quad(x\in\D),\label{eq:representation}\\
 \max\{\norm{A},\norm{B}\}=1,\qquad AB=0,\qquad \pi(B)=0.\label{eq:rep-properties}
\end{gather}
Evaluation at \(A\) and at \(B\) is upper semicontinuous on
\(S(\M)\). Also
\[
 A\ge\iota(\pi(A)),\qquad B\ge\iota(\pi(B)).
\]
\end{proposition}
\begin{proof}
Choose an almost-geodesic net \(z_i\) for \(h\), and put
\[
 r_i=\dT(1,z_i),\qquad A_i=e^{-r_i}z_i^{-1},\qquad B_i=e^{-r_i}z_i.
\]
By Lemmas~\ref{lem:metric} and \ref{lem:almost}, \(r_i\to\infty\).
The elements \(A_i,B_i\) are positive contractions and
\[
 \max\{\norm{A_i},\norm{B_i}\}=1,\qquad A_iB_i=e^{-2r_i}1.
\]
Fix \(\varepsilon>0\), and put \(\delta_{ij}=\dT(z_i,z_j)\).
For all sufficiently large \(i\le j\), the almost-geodesic condition
gives
\[
 \delta_{ij}-r_j\le\varepsilon-r_i.
\]
By \eqref{eq:order-ball},
\[
 e^{-\delta_{ij}}z_i\le z_j\le e^{\delta_{ij}}z_i.
\]
The right inequality gives
\[
 B_j=e^{-r_j}z_j\le e^{\delta_{ij}-r_j}z_i
 \le e^\varepsilon B_i.
\]
Inverting the left inequality gives
\(z_j^{-1}\le e^{\delta_{ij}}z_i^{-1}\), and hence
\[
 A_j=e^{-r_j}z_j^{-1}\le e^{\delta_{ij}-r_j}z_i^{-1}
 \le e^\varepsilon A_i.
\]
Apply Lemma~\ref{lem:order-limit} to obtain \(A,B\).
That lemma gives upper semicontinuity and the normal-part inequalities.
For each \(x\in\D\), both \(x\) and \(x^{-1}\) are positive
invertible elements of \(\M\). Membership of \(x^{-1}\) in \(\D\) is not required:
Lemma~\ref{lem:order-limit} applies to every positive invertible element. Thus the lemma gives
convergence of both norms in
\[
 e^{h_{z_i}(x)}=\max\{q_{A_i}(x),q_{B_i}(x^{-1})\}.
\]
This proves \eqref{eq:representation}. Taking \(x=1\) in the norm
limits gives the norm condition in \eqref{eq:rep-properties}.

For a fixed \(\varepsilon>0\), we have
\(A\le e^\varepsilon A_i\) and \(B\le e^\varepsilon B_i\) eventually.
Since \(A_i\) and \(B_i\) commute and \(A_iB_i=e^{-2r_i}1\),
\[
 A_i^{1/2}B_iA_i^{1/2}=e^{-2r_i}1.
\]
Consequently,
\[
 \begin{split}
 \norm{A^{1/2}B^{1/2}}^2
 &\le e^\varepsilon\norm{B^{1/2}A_iB^{1/2}}\\
 &=e^\varepsilon\norm{A_i^{1/2}BA_i^{1/2}}
 \le e^{2\varepsilon}e^{-2r_i}.
 \end{split}
\]
Keep \(\varepsilon\) fixed and let \(i\) tend to its limit.
Since \(r_i\to\infty\), we obtain \(A^{1/2}B^{1/2}=0\). Hence
\[
 AB=A^{1/2}(A^{1/2}B^{1/2})B^{1/2}=0.
\]
Finally, \(\varphi(z_i)=1\), so
\[
 \widehat\varphi(B)=\lim_i\varphi(B_i)
 =\lim_i e^{-r_i}=0.
\]
Normality of \(\varphi\) and \eqref{eq:normal-extension} give
\[
 \varphi(\pi(B))=\widehat\varphi(B)=0.
\]
Since \(\pi\) is positive, \(\pi(B)\in\M_+\). Faithfulness of
\(\varphi\) on \(\M\) therefore gives \(\pi(B)=0\).
We do not use faithfulness of \(\widehat\varphi\) on \(\M^{**}\).
\end{proof}

\begin{remark}\label{rem:singular}
For an infinite-dimensional factor, the condition \(\pi(B)=0\)
does not by itself imply \(B=0\).
The extension \(\widehat\varphi\) need not be faithful on \(\M^{**}\).
We have proved a necessary representation of Busemann functions.
We do not assert that every pair satisfying
\eqref{eq:rep-properties} gives a Busemann function.
For a matrix factor, the canonical maps \(\iota\) and \(\pi\) are
inverse isomorphisms, so \(\pi(B)=0\) already gives \(B=0\).
In the infinite-dimensional case, we keep \(\M\) distinct from its
\(C^*\)-bidual \(\M^{**}\).
\end{remark}

\section{Projection functions and partners}\label{sec:projections}
For a nonzero proper projection \(p\in\M\), define
\[
 \eta_p(x)=\log\norm{pxp},\qquad x\in\D.
\]

\begin{lemma}\label{lem:collapse}
Every \(\eta_p\) belongs to \(\BB_1(\D)\).
More precisely, let \(\alpha=\varphi(p)\) and
\begin{equation}\label{eq:collapse}
 z_t=tp+c_t(1-p),\qquad
 c_t=\frac{1-\alpha t}{1-\alpha},\qquad 0<t<1.
\end{equation}
For every \(a\in\M_+^\circ\),
\begin{equation}\label{eq:profile-limit}
 \lim_{t\downarrow0}\bigl(\dT(a,z_t)+\log t\bigr)=\log\norm{pap}.
\end{equation}
For all sufficiently small \(0<t\le u\),
\[
 \dT(1,z_t)=-\log t,\qquad \dT(z_t,z_u)=\log(u/t).
\]
\end{lemma}
\begin{proof}
Faithfulness gives \(0<\alpha<1\). For \(0<t<1\),
\[
 c_t-1=\frac{\alpha(1-t)}{1-\alpha}>0,
\]
so \(c_t>1>t>0\). Thus \(z_t\) is positive and invertible, with
\[
 z_t^{-1}=t^{-1}p+c_t^{-1}(1-p).
\]
Also
\[
 \varphi(z_t)=\alpha t+(1-\alpha)c_t=1.
\]
Hence \(z_t\in\D\), and \(\norm{z_t}=c_t\le(1-\alpha)^{-1}\).
Moreover,
\[
 tz_t^{-1}=p+\frac{t}{c_t}(1-p)\longrightarrow p
\]
in norm. For fixed \(a\in\M_+^\circ\), the gauge formula gives
\[
 tM(a/z_t)
 =\norm{a^{1/2}(tz_t^{-1})a^{1/2}}
 \longrightarrow\norm{a^{1/2}pa^{1/2}}=\norm{pap}.
\]
The last equality follows from the \(C^*\)-identity.
Since \(a>0\) and \(p\ne0\), we have \(\norm{pap}>0\).
On the other hand,
\[
 M(z_t/a)\le(1-\alpha)^{-1}\norm{a^{-1}},
 \qquad tM(z_t/a)\longrightarrow0.
\]
Consequently,
\[
 \begin{aligned}
 \dT(a,z_t)+\log t
 &=\log\max\{tM(a/z_t),tM(z_t/a)\}\\
 &\longrightarrow\log\norm{pap}.
 \end{aligned}
\]
This proves \eqref{eq:profile-limit}.

Choose \(t_0>0\) with
\(t_0\le1-\alpha\) and \(t_0\le(2\alpha)^{-1}\).
For \(t\le t_0\),
\[
 tc_t=\frac{t(1-\alpha t)}{1-\alpha}
 \le\frac{t}{1-\alpha}\le1.
\]
Since \(\norm{z_t^{-1}}=t^{-1}\) and \(\norm{z_t}=c_t\), we get
\(\dT(1,z_t)=-\log t\).
For \(0<t\le u\le t_0\), we have \(c_t\ge c_u\). As
\(z_t,z_u\) commute, their directed gauges are
\[
 \begin{aligned}
 M(z_t/z_u)&=\max\{t/u,c_t/c_u\}=c_t/c_u,\\
 M(z_u/z_t)&=\max\{u/t,c_u/c_t\}=u/t.
 \end{aligned}
\]
The function \(s\mapsto s(1-\alpha s)\) is increasing on
\((0,t_0]\), since its derivative is \(1-2\alpha s\ge0\).
Thus \(t(1-\alpha t)\le u(1-\alpha u)\), which gives
\(c_t/c_u\le u/t\). Hence \(\dT(z_t,z_u)=\log(u/t)\), and
\[
 \dT(1,z_t)=\dT(1,z_u)+\dT(z_u,z_t).
\]
Order the tail \(0<t\le t_0\) by decreasing \(t\), so that a smaller
parameter is a later index. This equality proves the almost-geodesic
condition with zero error.

For each \(x\in\D\), equation~\eqref{eq:profile-limit} gives
\[
 h_{z_t}(x)=\dT(x,z_t)-\dT(1,z_t)
 =\dT(x,z_t)+\log t\longrightarrow\eta_p(x).
\]
Thus \(\eta_p\) is a pointwise limit of normalized distance functions
along an almost-geodesic net. It remains to exclude an internal
function. Since \(pz_tp=tp\),
\[
 \eta_p(z_t)=\log t\longrightarrow-\infty.
\]
For every fixed \(z\in\D\), however,
\[
 h_z(x)=\dT(x,z)-\dT(1,z)\ge-\dT(1,z)\qquad(x\in\D).
\]
Thus \(\eta_p\ne h_z\) for every \(z\in\D\). By Definition~3.1,
\(\eta_p\) is a Busemann function.
Along this tail,
\[
 e^{-\dT(1,z_t)}z_t^{-1}=tz_t^{-1}\longrightarrow p,\qquad
 e^{-\dT(1,z_t)}z_t=tz_t\longrightarrow0
\]
in norm. In particular, \((\iota(p),0)\) is a representation of
\(\eta_p\) of the form in Proposition~\ref{prop:representation}.
\end{proof}

\begin{lemma}\label{lem:projection-label}
If \(\eta_p=\eta_q\) on \(\D\), where \(0<p,q<1\), then \(p=q\).
\end{lemma}
\begin{proof}
Let \(x\in\M_+^\circ\) and put \(y=x/\varphi(x)\in\D\).
Both compression norms are positive. Exponentiating the equality
\(\eta_p(y)=\eta_q(y)\) gives
\[
 \frac{\norm{pxp}}{\varphi(x)}
 =\norm{pyp}=\norm{qyq}
 =\frac{\norm{qxq}}{\varphi(x)}.
\]
Cancelling the positive scalar yields
\[
 \norm{pxp}=\norm{qxq}\qquad(x\in\M_+^\circ).
\]

Fix \(\varepsilon>0\), and put
\(x_\varepsilon=1-q+\varepsilon1\). Since
\(x_\varepsilon\ge\varepsilon1\), this element is positive and
invertible. Also
\[
 qx_\varepsilon q=\varepsilon q,\qquad
 px_\varepsilon p=p(1-q)p+\varepsilon p.
\]
As \(q\ne0\), the first compression has norm \(\varepsilon\).
The element \(a=p(1-q)p\) is positive in the corner algebra
\(p\M p\), whose identity is \(p\). Spectral translation in this
algebra gives \(\norm{a+\varepsilon p}=\norm{a}+\varepsilon\).
Its norm is the norm inherited from \(\M\). Hence
\[
 \norm{p(1-q)p}+\varepsilon
 =\norm{px_\varepsilon p}
 =\norm{qx_\varepsilon q}=\varepsilon.
\]
Thus \(p(1-q)p=0\). Since
\[
 ((1-q)p)^*((1-q)p)=p(1-q)^2p=p(1-q)p=0,
\]
the \(C^*\)-identity gives \((1-q)p=0\). Thus \(qp=p\), and taking
adjoints gives \(pq=p\). This means \(p\le q\).
Interchanging \(p,q\) gives \(q\le p\), and therefore \(p=q\).
\end{proof}

\begin{lemma}\label{lem:projection-order}
For nonzero proper projections \(p,q\in\M\),
\[
 p\le q\quad\Longleftrightarrow\quad
 \eta_p(x)\le\eta_q(x)\quad(x\in\D).
\]
\end{lemma}
\begin{proof}
Suppose first that \(p\le q\). Then \(pq=qp=p\), and for every
\(x>0\),
\[
 pxp=p(qxq)p,\qquad
 \norm{pxp}\le\norm{p}^2\norm{qxq}=\norm{qxq}.
\]
Both compression norms are positive. Taking logarithms gives
\(\eta_p(x)\le\eta_q(x)\) for \(x\in\D\).

Conversely, suppose that \(\eta_p(y)\le\eta_q(y)\) for every
\(y\in\D\). Let \(x\in\M_+^\circ\) and put \(y=x/\varphi(x)\in\D\).
Exponentiating the
inequality at \(y\) gives
\[
 \frac{\norm{pxp}}{\varphi(x)}
 =\norm{pyp}\le\norm{qyq}
 =\frac{\norm{qxq}}{\varphi(x)}.
\]
Cancelling the common positive scalar yields
\[
 \norm{pxp}\le\norm{qxq}\qquad(x\in\M_+^\circ).
\]
Fix \(\varepsilon>0\), and take
\(x_\varepsilon=1-q+\varepsilon1\). This element is positive
and invertible, since \(x_\varepsilon\ge\varepsilon1\). We have
\[
 px_\varepsilon p=p(1-q)p+\varepsilon p,\qquad
 qx_\varepsilon q=\varepsilon q.
\]
The element \(a=p(1-q)p\) is positive in \(p\M p\), whose
identity is \(p\). Spectral translation gives
\(\norm{a+\varepsilon p}=\norm{a}+\varepsilon\), using the norm
inherited from \(\M\). Since \(q\ne0\), it follows that
\[
 \norm{p(1-q)p}+\varepsilon
 =\norm{px_\varepsilon p}
 \le\norm{qx_\varepsilon q}=\varepsilon.
\]
Thus \(p(1-q)p=0\). Since
\[
 ((1-q)p)^*((1-q)p)=p(1-q)^2p=p(1-q)p=0,
\]
the \(C^*\)-identity gives \((1-q)p=0\). Hence \(qp=p\), and
adjoints give \(pq=p\). Therefore \(p\le q\).
\end{proof}

\begin{definition}\label{def:partner}
Let \(h,k\in\BB_o(X)\). We call \(k\) a partner of \(h\), and write
\(h\bowtie_o k\), if the following conditions hold:
\begin{enumerate}
\item \(\max\{h(x),k(x)\}\ge0\) for every \(x\in X\);
\item there is a sequence \(x_n\in X\) with
\(h(x_n)\to-\infty\) and \(\sup_n k(x_n)<\infty\);
\item there is a sequence \(y_n\in X\) with
\(k(y_n)\to-\infty\) and \(\sup_n h(y_n)<\infty\).
\end{enumerate}
If the set of partners of \(h\) has a pointwise least element, denote
it by \(\Pi_o(h)\). Define
\[
 \PP_o(X)=
 \{h\in\BB_o(X):\Pi_o(h),\Pi_o^2(h)\text{ exist and }\Pi_o^2(h)=h\}.
\]
\end{definition}

The order here is the pointwise order of real functions.
A least partner is below every partner. It is not merely minimal.
We do not assume that every Busemann function has a partner.
We omit the subscript \(1\) on \(\bowtie\) and \(\Pi\) for \(\D\).

We write \(\RR_o(X)=\min\PP_o(X)\) for its set of pointwise minimal
elements. Thus \(h\in\RR_o(X)\) if \(h\in\PP_o(X)\) and
\(k\in\PP_o(X)\), \(k\le h\), imply \(k=h\).

\begin{lemma}\label{lem:invariance}
Let \(T:(X,d,o)\to(Y,d',o')\) be a surjective isometry with
\(T(o)=o'\). The map
\[
 h\longmapsto h\circ T^{-1}
\]
is an order-preserving bijection from \(\BB_o(X)\) onto
\(\BB_{o'}(Y)\). It preserves the partner relation and least
partners whenever they exist. It therefore maps \(\PP_o(X)\)
onto \(\PP_{o'}(Y)\), and maps \(\RR_o(X)\) onto \(\RR_{o'}(Y)\).
\end{lemma}
\begin{proof}
Write \(\Lambda h=h\circ T^{-1}\). Since \(T\) preserves distances
and \(T(o)=o'\), the image of an almost-geodesic net \((z_i)\)
is almost geodesic. For its normalized distance functions,
\[
 h'_{Tz_i}(y)=d'(y,Tz_i)-d'(o',Tz_i)
 =d(T^{-1}y,z_i)-d(o,z_i)=h_{z_i}(T^{-1}y).
\]
Thus \(h_{z_i}\to h\) pointwise implies
\(h'_{Tz_i}\to\Lambda h\) pointwise. If \(\Lambda h=h'_w\)
for some \(w\in Y\), surjectivity gives \(w=Tz\) for some
\(z\in X\). The same identity then gives \(h=h_z\).
Consequently a Busemann function is sent to a Busemann function.
Applying the argument to \(T^{-1}\) gives the inverse correspondence,
\(k\mapsto k\circ T\). Hence \(\Lambda\) is a bijection of the
Busemann function sets. Surjectivity also gives
\[
 h\le k\text{ on }X
 \quad\Longleftrightarrow\quad
 \Lambda h\le\Lambda k\text{ on }Y.
\]

Suppose \(h\bowtie_o k\). For every \(y\in Y\),
\[
 \max\{\Lambda h(y),\Lambda k(y)\}
 =\max\{h(T^{-1}y),k(T^{-1}y)\}\ge0.
\]
If \((x_n)\) satisfies the second partner condition, then
\[
 \Lambda h(Tx_n)=h(x_n)\longrightarrow-\infty,
 \qquad \sup_n\Lambda k(Tx_n)=\sup_n k(x_n)<\infty.
\]
If \((y_n)\) satisfies the third condition, its image satisfies
\[
 \Lambda k(Ty_n)=k(y_n)\longrightarrow-\infty,
 \qquad \sup_n\Lambda h(Ty_n)=\sup_n h(y_n)<\infty.
\]
Thus \(\Lambda h\bowtie_{o'}\Lambda k\). The same argument with
\(T^{-1}\) proves the converse. In particular, \(\Lambda\) maps
the partner set of \(h\) bijectively onto that of \(\Lambda h\).

Suppose \(p=\Pi_o(h)\) exists. Then \(\Lambda p\) is a partner
of \(\Lambda h\). For any partner \(k'\) of \(\Lambda h\), the
function \(\Lambda^{-1}k'\) is a partner of \(h\). Hence
\(p\le\Lambda^{-1}k'\), and therefore \(\Lambda p\le k'\).
Thus \(\Lambda p\) is the least partner of \(\Lambda h\).
The inverse argument proves that existence is preserved in both
directions, and
\[
 \Pi_{o'}(\Lambda h)=\Lambda(\Pi_o(h))
\]
whenever either side is defined. Applying this identity twice gives
\[
 \Pi_{o'}^2(\Lambda h)=\Lambda(\Pi_o^2(h))
\]
whenever the iterates exist. Existence of the iterates is also preserved.
It follows that \(h\in\PP_o(X)\) if and only if
\(\Lambda h\in\PP_{o'}(Y)\).

Finally, let \(h\in\RR_o(X)\), and suppose
\(k'\in\PP_{o'}(Y)\) with \(k'\le\Lambda h\). Then
\(\Lambda^{-1}k'\in\PP_o(X)\) and \(\Lambda^{-1}k'\le h\).
Minimality of \(h\) gives \(\Lambda^{-1}k'=h\), so
\(k'=\Lambda h\). Thus \(\Lambda h\in\RR_{o'}(Y)\).
Applying the same argument to the inverse correspondence proves
\(\Lambda(\RR_o(X))=\RR_{o'}(Y)\).
\end{proof}

For \(0\le T\le1\) in \(\M^{**}\) whose evaluation is upper
semicontinuous on \(S(\M)\), put
\[
 K_T=\{\omega\in S(\M):\omega(T)=1\}.
\]
This is a compact face, possibly empty. It is nonempty exactly when
\(\norm{T}=1\): the norm is the supremum over the canonical normal
states of \(\M^{**}\), namely \(S(\M)\), and upper semicontinuity
attains that supremum on this compact space.
Indeed, upper semicontinuity makes \(K_T\) closed. If a nontrivial
convex combination of states takes value \(1\) at \(T\), both
states do so, since their values are at most \(1\). This proves
the face assertion.

\begin{lemma}\label{lem:perturbation}
Let \(T\) be as above and \(a=a^*\in\M\). Suppose either
\(\norm{T}<1\), or \(\omega(a)<0\) for every \(\omega\in K_T\).
Then there are \(c,t_0>0\) such that
\[
 q_T(1+ta)\le1-ct\qquad(0<t<t_0).
\]
If instead \(\omega(a)>0\) on \(K_T\), or \(\norm{T}<1\), then,
after changing \(c,t_0\) if necessary,
\[
 q_T((1+ta)^{-1})\le1-ct\qquad(0<t<t_0).
\]
\end{lemma}
\begin{proof}
First suppose that \(\beta=\norm{T}<1\), and put
\(c=(1-\beta)/2\). Choose \(t_0>0\) so that
\[
 t_0(\beta\norm{a}+c)\le1-\beta,
 \qquad t_0\norm{a}<1/2.
\]
Then \(1+ta\) is positive and invertible for \(0<t<t_0\), and
\[
 q_T(1+ta)\le\beta(1+t\norm{a})\le1-ct.
\]

Now suppose that \(\norm{T}=1\). The set \(K_T\) is nonempty
and compact. Since \(a\in\M\), evaluation at \(a\) is continuous
on \(S(\M)\). Thus there is \(\delta>0\) such that
\(\omega(a)\le-3\delta\) on \(K_T\). We claim that some
\(\eta>0\) satisfies
\[
 \omega(T)>1-\eta\quad\Longrightarrow\quad\omega(a)\le-2\delta.
\]
Otherwise, for each \(n\ge1\), choose a state \(\omega_n\) with
\(\omega_n(T)>1-1/n\) and \(\omega_n(a)>-2\delta\).
By compactness, a subnet converges to a state \(\omega\).
Upper semicontinuity gives \(\omega(T)\ge1\), so \(\omega\in K_T\).
Continuity of evaluation at \(a\) gives \(\omega(a)\ge-2\delta\),
a contradiction. No sequential compactness is needed here.

Put \(S=T^{1/2}\). For each state, using its canonical extension
to \(\M^{**}\), expand
\[
 SaS-a=(S-1)aS+a(S-1).
\]
Cauchy--Schwarz and \(0\le S\le1\) give
\[
 \begin{aligned}
 |\omega((S-1)aS)|
 &\le\omega((S-1)^2)^{1/2}\omega(Sa^2S)^{1/2}
 \le\norm{a}\,\omega((1-S)^2)^{1/2},\\
 |\omega(a(S-1))|
 &\le\omega(a^2)^{1/2}\omega((S-1)^2)^{1/2}
 \le\norm{a}\,\omega((1-S)^2)^{1/2}.
 \end{aligned}
\]
Since \((1-T^{1/2})^2\le1-T\), we obtain
\begin{equation}\label{eq:state-estimate}
 \left|\omega(T^{1/2}aT^{1/2})-\omega(a)\right|
 \le2\norm{a}\sqrt{1-\omega(T)}.
\end{equation}
Shrink \(\eta\) so that \(2\norm{a}\sqrt{\eta}\le\delta\).
If \(\omega(T)>1-\eta\), then
\(\omega(T^{1/2}aT^{1/2})\le-\delta\), and hence
\[
 \omega(T^{1/2}(1+ta)T^{1/2})\le1-\delta t.
\]
For every remaining state, the same expression is at most
\(1-\eta+t\norm{a}\). Choose \(t_0>0\) with
\[
 t_0\norm{a}\le\eta/2,\qquad t_0\delta\le\eta/2,
 \qquad t_0\norm{a}<1/2.
\]
Then \(1+ta\) is positive and invertible for \(0<t<t_0\), and
\[
 1-\eta+t\norm{a}\le1-\eta/2\le1-\delta t.
\]
Thus the bound \(1-\delta t\) holds for every state. Taking the
supremum over states proves the first assertion with \(c=\delta\).

For the second assertion, apply the first one to \(-a\).
Under either of the stated hypotheses, there are \(c_1,s_0>0\) such that
\[
 q_T(1-ta)\le1-c_1t\qquad(0<t<s_0).
\]
If \(t\norm{a}\le1/2\), then \(1+ta\) is positive and invertible,
\(\norm{(1+ta)^{-1}}\le2\), and
\[
 (1+ta)^{-1}-(1-ta)=t^2a^2(1+ta)^{-1}.
\]
Consequently,
\[
 \norm{(1+ta)^{-1}-(1-ta)}\le2t^2\norm{a}^2.
\]
For positive invertible \(y,z\), the reverse triangle inequality gives
\[
 \begin{aligned}
 |q_T(y)-q_T(z)|
 &\le\norm{T^{1/2}(y-z)T^{1/2}}\\
 &\le\norm{T}\,\norm{y-z}\le\norm{y-z}.
 \end{aligned}
\]
Therefore
\[
 q_T((1+ta)^{-1})\le1-c_1t+2t^2\norm{a}^2.
\]
If \(\norm{a}>0\), choose \(t_0>0\) with
\[
 t_0\le s_0,\qquad t_0\norm{a}\le1/2,
 \qquad t_0\le\frac{c_1}{4\norm{a}^2}.
\]
Then \(2t^2\norm{a}^2\le(c_1/2)t\) for \(0<t<t_0\).
If \(a=0\), the error is zero and we take \(t_0\le s_0\).
In both cases the second assertion follows with \(c=c_1/2\).
\end{proof}

\begin{lemma}\label{lem:separation}
Suppose \(h\bowtie k\) in \(\BB_1(\D)\), and choose representations
\[
 e^{h(x)}=\max\{q_A(x),q_B(x^{-1})\},\qquad
 e^{k(x)}=\max\{q_C(x),q_D(x^{-1})\}
\]
as in Proposition~\ref{prop:representation}. Then
\[
 AD=BC=0,\qquad
 \varphi\in\conv(K_A\cup K_C).
\]
\end{lemma}
\begin{proof}
Use a sequence \(x_n\) in the second condition of
Definition~\ref{def:partner}. The representation of \(h\) gives
\(q_A(x_n),q_B(x_n^{-1})\to0\). The representation of \(k\)
and the upper bound on \(k(x_n)\) show that
\(q_C(x_n),q_D(x_n^{-1})\) are bounded. Factor
\[
 \begin{aligned}
 A^{1/2}D^{1/2}
 &=(A^{1/2}x_n^{1/2})(x_n^{-1/2}D^{1/2}),\\
 C^{1/2}B^{1/2}
 &=(C^{1/2}x_n^{1/2})(x_n^{-1/2}B^{1/2}).
 \end{aligned}
\]
The squared norms of the two factors in the first line are
\(q_A(x_n)\) and \(q_D(x_n^{-1})\), respectively, by the
\(C^*\)-identity. Similarly for the second line. Hence
\[
 \begin{aligned}
 \norm{A^{1/2}D^{1/2}}
 &\le q_A(x_n)^{1/2}q_D(x_n^{-1})^{1/2}\longrightarrow0,\\
 \norm{C^{1/2}B^{1/2}}
 &\le q_C(x_n)^{1/2}q_B(x_n^{-1})^{1/2}\longrightarrow0.
 \end{aligned}
\]
The left sides are independent of \(n\). Thus
\(A^{1/2}D^{1/2}=C^{1/2}B^{1/2}=0\), which gives
\(AD=CB=0\). Taking adjoints gives \(BC=0\) as well.
Together with \(AB=CD=0\) from Proposition~\ref{prop:representation},
these equalities show that \(A,C\) annihilate both \(B,D\).

Put
\[
 K_-=\conv(K_A\cup K_C),\qquad
 K_+=\conv(K_B\cup K_D),\qquad
 Q=\supp(B)\vee\supp(D)\in\M^{**}.
\]
Each nonempty set \(K_-\) or \(K_+\) is compact and convex.
Indeed, the convex hull of two nonempty compact convex sets is the
image of their product with \([0,1]\) under
\((\mu,\nu,t)\mapsto t\mu+(1-t)\nu\). Empty constituent sets
can be omitted.

We use canonical normal extensions when evaluating states at bidual
elements. If \(\omega(T)=1\) for a positive contraction \(T\), then
\(\omega(1-T)=0\). Each spectral projection
\(1_{[1/n,\infty)}(1-T)\) is at most \(n(1-T)\), so its value
under \(\omega\) is zero. These projections increase to
\(\supp(1-T)\). Normality of the extension gives
\(\omega(\supp(1-T))=0\). Hence the extension is supported on
\(e_T=1_{\{1\}}(T)\).
The orthogonality already proved gives
\[
 \supp(A),\supp(C)\le1-Q,
 \qquad e_A,e_C\le1-Q,
 \qquad e_B,e_D\le Q.
\]
It follows, also for convex combinations, that
\[
 \mu(Q)=0\quad(\mu\in K_-),\qquad
 \nu(Q)=1\quad(\nu\in K_+).
\]
Since the normal \(*\)-homomorphism \(\pi\) preserves supports and
joins of projections,
\[
 \pi(\supp(B))=\supp(\pi(B))=0,\qquad
 \pi(\supp(D))=\supp(\pi(D))=0,
\]
and therefore \(\pi(Q)=0\). By normality of \(\varphi\) and
\eqref{eq:normal-extension},
\(\widehat\varphi(Q)=\varphi(\pi(Q))=0\).

Suppose that \(\varphi\notin K_-\). If both sets are nonempty, put
\[
 V=\conv\bigl((K_--\varphi)\cup(\varphi-K_+)\bigr).
\]
This set is compact and convex. If
\(0=t(\mu-\varphi)+(1-t)(\varphi-\nu)\), evaluation at \(Q\)
gives \(0=-(1-t)\). Hence \(t=1\) and \(\mu=\varphi\), a
contradiction. Thus \(0\notin V\).
If \(K_+\) is empty, use \(V=K_--\varphi\); it excludes zero
by the assumption. If \(K_-\) is empty, use
\(V=\varphi-K_+\); every element has value \(-1\) at \(Q\),
so again \(0\notin V\). Both sets cannot be empty: the norm conditions in
Proposition~\ref{prop:representation} imply that at least one of
\(K_A,K_B,K_C,K_D\) is nonempty. Thus in every case \(V\) is nonempty,
compact, convex, and excludes zero.

Strict separation from zero in the weak* topology of the real dual
pair \((\M_{\sa}^*,\M_{\sa})\) gives \(a_0=a_0^*\in\M\).
Choose its sign so that \(\sup_{v\in V}v(a_0)<0\). There is
\(\gamma>0\) such that
\[
 (\mu-\varphi)(a_0)\le-\gamma\quad(\mu\in K_-),\qquad
 (\varphi-\nu)(a_0)\le-\gamma\quad(\nu\in K_+),
\]
with conditions on empty sets omitted. Put
\(a=a_0-\varphi(a_0)1\). Since all the functionals in \(K_-\)
and \(K_+\) are states, we obtain
\[
 \varphi(a)=0,\qquad
 \mu(a)\le-\gamma\quad(\mu\in K_-),\qquad
 \nu(a)\ge\gamma\quad(\nu\in K_+).
\]
The same calculation applies when one of the two sets is empty.
Evaluation at \(Q\) was used only to exclude zero from \(V\);
no weak* continuity of that evaluation was needed. The continuous
separating functional is evaluation at \(a_0\in\M\), not at \(Q\).

For \(A\) and \(C\), apply the first assertion of
Lemma~\ref{lem:perturbation}: evaluation at \(a\) is negative on
each nonempty top face. For \(B\) and \(D\), apply its second
assertion, since evaluation at \(a\) is positive on each nonempty
top face. An empty top face implies that the corresponding element
has norm less than one, so the other hypothesis of that lemma applies.
Let \(s_A,s_C,s_B,s_D>0\) be the four resulting thresholds.
Choose
\[
 0<t<\min\{s_A,s_C,s_B,s_D,(2(1+\norm{a}))^{-1}\}.
\]
Then \(x=1+ta\) is positive and invertible, and
\(\varphi(x)=1+t\varphi(a)=1\), so \(x\in\D\).
All four estimates hold at this same \(t\), and give
\[
 q_A(x),\ q_C(x),\ q_B(x^{-1}),\ q_D(x^{-1})<1.
\]
The representations imply \(h(x)<0\) and \(k(x)<0\), contrary
to the first partner condition. Hence
\(\varphi\in\conv(K_A\cup K_C)\).
\end{proof}

\section{Recognition in finite factors}\label{sec:finite}
Throughout this section, \(\M\ne\C\) is a finite factor with
normalized faithful normal trace \(\tau\). Fix
\[
 w\in\M_+^\circ,\qquad\tau(w)=1,\qquad
 \varphi(x)=\tau(wx),\qquad\D=D_\varphi(\M).
\]
The element \(w\) is the density of \(\varphi\) with respect to \(\tau\).
It is bounded and invertible. We use this class of densities because
congruence changes the base point of a trace slice.

\begin{lemma}\label{lem:bounded-density}
If \(0\le\psi\le\varphi\), then \(\psi\) is normal and there is a unique
\(u\in\M_+\) such that
\[
 0\le u\le w,\qquad \psi(x)=\tau(ux)\quad(x\in\M).
\]
\end{lemma}
\begin{proof}
Traciality gives
\[
 \varphi(x)=\tau(w^{1/2}xw^{1/2}).
\]
The map \(x\mapsto w^{1/2}xw^{1/2}\) is positive and normal.
Thus \(\varphi\) is normal, since \(\tau\) is normal.
For any bounded increasing net \(0\le x_i\uparrow x\),
\[
 0\le\psi(x)-\psi(x_i)=\psi(x-x_i)
 \le\varphi(x-x_i)\longrightarrow0.
\]
Hence \(\psi(x_i)\uparrow\psi(x)\), and the monotone-net criterion
for positive functionals shows that \(\psi\) is normal.
This does not use a density representation of \(\psi\).

First consider a positive functional \(\psi\) with \(\psi\le\tau\).
Put
\[
 \mathcal K=\{\tau(a\,\cdot):0\le a\le1\}.
\]
For \(x\ge0\) and \(0\le a\le1\),
\[
 0\le\tau(ax)=\tau(x^{1/2}ax^{1/2})\le\tau(x).
\]
Thus the elements of \(\mathcal K\) are positive bounded functionals.
The order interval \([0,1]\) is ultraweakly compact in \(\M\).
For every fixed \(x\in\M\), the functional
\(a\mapsto\tau(ax)\) is ultraweakly continuous, by normality of
\(\tau\) and separate ultraweak continuity of multiplication.
Therefore \(a\mapsto\tau(a\,\cdot)\) is continuous from this
interval to \((\M^*,\sigma(\M^*,\M))\). Its image
\(\mathcal K\) is compact and convex.

Let \(x=x^*\in\M\), and write \(x=x_+-x_-\).
For \(0\le a\le1\), positivity and traciality give
\[
 \tau(ax_-)=\tau(x_-^{1/2}ax_-^{1/2})\ge0,
 \qquad
 \tau((1-a)x_+)=\tau(x_+^{1/2}(1-a)x_+^{1/2})\ge0.
\]
Consequently \(\tau(ax)\le\tau(x_+)\).
The projection \(e=1_{(0,\infty)}(x)\) belongs to \(\M\),
satisfies \(0\le e\le1\), and gives \(ex=x_+\). Hence
\[
 \sup_{\rho\in\mathcal K}\rho(x)=\tau(x_+).
\]
On the other hand,
\[
 \psi(x)=\psi(x_+)-\psi(x_-)\le\psi(x_+)\le\tau(x_+).
\]
If \(\psi\notin\mathcal K\), strict separation of the point
\(\psi\) from the compact convex set \(\mathcal K\), in the
weak* topology of the real space of selfadjoint functionals, gives
a selfadjoint \(x\in\M\) such that
\[
 \psi(x)>\sup_{\rho\in\mathcal K}\rho(x)=\tau(x_+).
\]
Here continuous real linear functionals are evaluations at
selfadjoint elements of \(\M\). This contradicts the preceding
inequality. Thus \(\psi\in\mathcal K\), and
\(\psi=\tau(a\,\cdot)\) for some \(0\le a\le1\).

Return to \(0\le\psi\le\varphi\), and define
\[
 \psi_0(x)=\psi(w^{-1/2}xw^{-1/2}).
\]
The inverse square root is bounded because \(w\) is positive and
invertible. For \(x\ge0\),
\[
 \begin{aligned}
 0\le\psi_0(x)
 &\le\varphi(w^{-1/2}xw^{-1/2})\\
 &=\tau\bigl(w^{1/2}(w^{-1/2}xw^{-1/2})w^{1/2}\bigr)
 =\tau(x).
 \end{aligned}
\]
Thus \(0\le\psi_0\le\tau\). By the case just proved,
\(\psi_0=\tau(a\,\cdot)\) for some \(0\le a\le1\).
For every \(x\in\M\), traciality gives
\[
 \begin{aligned}
 \psi(x)&=\psi_0(w^{1/2}xw^{1/2})\\
 &=\tau(aw^{1/2}xw^{1/2})
 =\tau(w^{1/2}aw^{1/2}x).
 \end{aligned}
\]
Set \(u=w^{1/2}aw^{1/2}\). Positivity of congruence gives
\[
 0\le u\le w^{1/2}1w^{1/2}=w.
\]
This proves the required representation and bound, without assuming
that \(a\) commutes with \(w\).

Finally, if positive elements \(u,v\in\M\) give the same
functional, then \(\tau((u-v)x)=0\) for every \(x\in\M\).
Take \(x=u-v\), which is selfadjoint, to get
\(\tau((u-v)^2)=0\). The element \((u-v)^2\) is positive.
Faithfulness of \(\tau\) gives \((u-v)^2=0\), and the
\(C^*\)-identity yields \(u=v\).
\end{proof}

The following density lemma is used in the alternative lifting
argument in Remark~\ref{rem:joins}.

\begin{lemma}\label{lem:normal-density}
Let \(p\ne0\) be a projection in \(\M\). The normal states supported
on \(p\) are weak* dense in
\[
 S_p(\M)=\{\omega\in S(\M):\omega(p)=1\}.
\]
\end{lemma}
\begin{proof}
Put \(\mathcal A=p\M p\), with identity \(p\). If
\(\omega\in S_p(\M)\), then \(\omega(1-p)=0\).
Cauchy--Schwarz gives
\(\omega((1-p)x)=\omega(x(1-p))=0\) for every \(x\in\M\).
Consequently \(\omega(x)=\omega(pxp)\).
Its restriction to \(\mathcal A\) is a state. Conversely, if
\(\rho\) is a state of \(\mathcal A\), then
\[
 \widetilde\rho(x)=\rho(pxp)\qquad(x\in\M)
\]
is a state of \(\M\), and \(\widetilde\rho(p)=1\).
Restriction and this extension are inverse affine maps.
They preserve normality: restriction to the corner preserves suprema
of bounded increasing positive nets, and extension is composition
with the normal compression map \(x\mapsto pxp\).
They are also weak* continuous. Restriction uses evaluation at fixed
elements of \(\mathcal A\); extension uses evaluation at the fixed
element \(pxp\in\mathcal A\) for each \(x\in\M\).
Thus they give a homeomorphism between \(S(\mathcal A)\), with
topology \(\sigma(\mathcal A^*,\mathcal A)\), and \(S_p(\M)\),
with the relative topology \(\sigma(\M^*,\M)\).

Let \(a=a^*\in\mathcal A\), and put
\(s=\max\operatorname{sp}_{\mathcal A}(a)\).
For \(\varepsilon>0\), let
\[
 q=1_{(s-\varepsilon,s]}(a)
\]
be the spectral projection computed in the corner algebra
\(\mathcal A\), whose identity is \(p\). Since \(s\) belongs to
the spectrum in this algebra, \(q\ne0\), and \(q\le p\).
Faithfulness of \(\tau\) gives \(\tau(q)>0\).
The functional
\[
 \rho_q(x)=\frac{\tau(qxq)}{\tau(q)}\qquad(x\in\mathcal A)
\]
is positive and normal, and \(\rho_q(p)=1\). It is therefore a
normal state of \(\mathcal A\). Spectral calculus in \(\mathcal A\)
shows that
\(b=q(a-(s-\varepsilon)p)q\) is positive and has support \(q\).
In particular, \(b\ne0\), so faithfulness gives \(\tau(b)>0\).
Hence
\[
 \rho_q(a)-(s-\varepsilon)=\frac{\tau(b)}{\tau(q)}>0.
\]
Every state \(\rho\) of \(\mathcal A\) satisfies \(\rho(a)\le s\),
since \(a\le sp\). Letting \(\varepsilon\downarrow0\), we obtain
\[
 \sup_{\rho\in S_{\mathrm n}(\mathcal A)}\rho(a)
 =s=\sup_{\rho\in S(\mathcal A)}\rho(a),
\]
where \(S_{\mathrm n}(\mathcal A)\) denotes the normal states.

This set is convex and nonempty; for example,
\(x\mapsto\tau(x)/\tau(p)\) is a normal state of \(\mathcal A\).
Let \(K\) be its closure in \(\sigma(\mathcal A^*,\mathcal A)\).
Since \(S(\mathcal A)\) is weak* compact, \(K\) is a compact
convex subset of \(S(\mathcal A)\). If a state
\(\rho_0\in S(\mathcal A)\) were outside \(K\), strict
Hahn--Banach separation in the real space of selfadjoint functionals
would give \(a=a^*\in\mathcal A\) with
\[
 \rho_0(a)>\sup_{\rho\in K}\rho(a)
 =\sup_{\rho\in S_{\mathrm n}(\mathcal A)}\rho(a).
\]
This contradicts the equality of suprema just proved.
Thus \(K=S(\mathcal A)\). Finally, the weak* homeomorphism above
carries the normal states of \(\mathcal A\) to exactly the normal
states in \(S_p(\M)\). Their weak* density follows.
\end{proof}

The density assertion also follows from the more general result in
\cite[Theorem~2.2]{Magajna}. We included the corner argument to specify
the topology and the support condition.

Choose a faithful normal representation of \(\M\) on a Hilbert space
\(H\). For a projection \(p\), define \(\kappa_w(p)\) by
\begin{equation}\label{eq:kappa}
 \kappa_w(p)H=(w^{-1}pH)^\perp=w(1-p)H.
\end{equation}

\begin{lemma}\label{lem:kappa}
The projection \(\kappa_w(p)\) belongs to \(\M\), and
\[
 \kappa_w^2(p)=p.
\]
If \(0<p<1\), then \(0<\kappa_w(p)<1\).
There are \(a,c\in\M_+\) such that
\[
 a+c=w,\qquad \supp(a)=p,\qquad \supp(c)=\kappa_w(p).
\]
Consequently, if \(0<p<1\),
\begin{equation}\label{eq:cover}
 \max\{\eta_p(x),\eta_{\kappa_w(p)}(x)\}\ge0
 \quad(x\in\D).
\end{equation}
\end{lemma}
\begin{proof}
Since \(w^{-1}\) is selfadjoint,
\[
 \begin{aligned}
 \xi\perp w^{-1}pH
 &\quad\Longleftrightarrow\quad w^{-1}\xi\perp pH\\
 &\quad\Longleftrightarrow\quad w^{-1}\xi\in(1-p)H\\
 &\quad\Longleftrightarrow\quad \xi\in w(1-p)H.
 \end{aligned}
\]
This proves the equality of spaces in \eqref{eq:kappa}.
Both \(w\) and \(w^{-1}\) are boundedly invertible, so their images
of closed subspaces are closed. In particular, \(w(1-p)H\) is closed.
For \(V=w(1-p)\in\M\), we have \(VV^*=w(1-p)w\).
The support of \(VV^*\) is the projection onto
\(\overline{\operatorname{Ran}V}=w(1-p)H\). Hence
\[
 \kappa_w(p)=\supp(w(1-p)w)\in\M.
\]
Also \(w^{-1}\kappa_w(p)H=(1-p)H\), and therefore
\[
 \kappa_w^2(p)H=(w^{-1}\kappa_w(p)H)^\perp=pH.
\]
This proves the involution formula. The definition gives
\(\kappa_w(0)=1\) and \(\kappa_w(1)=0\). If \(0<p<1\),
involution excludes \(\kappa_w(p)=0\) and \(\kappa_w(p)=1\).
Thus \(0<\kappa_w(p)<1\).

Let \(r\) be the projection onto the closed subspace
\(w^{-1/2}pH\). Applying the same support argument to
\(w^{-1/2}p\) gives
\[
 r=\supp(w^{-1/2}pw^{-1/2})\in\M.
\]
Put
\[
 a=w^{1/2}rw^{1/2},\qquad c=w^{1/2}(1-r)w^{1/2}.
\]
These elements are positive and satisfy \(a+c=w\).
If \(Y=w^{1/2}r\), then \(a=YY^*\) and
\[
 \operatorname{Ran}Y=w^{1/2}rH
 =w^{1/2}(w^{-1/2}pH)=pH.
\]
Thus \(\supp(a)=p\). The orthogonal-complement calculation above,
with \(w^{-1}\) replaced by \(w^{-1/2}\), gives
\[
 (1-r)H=(w^{-1/2}pH)^\perp=w^{1/2}(1-p)H.
\]
For \(Z=w^{1/2}(1-r)\), we have \(c=ZZ^*\) and
\[
 \operatorname{Ran}Z=w^{1/2}(1-r)H
 =w(1-p)H=\kappa_w(p)H.
\]
These ranges are closed, so \(\supp(c)=\kappa_w(p)\).
No commutation of \(w\) and \(p\), or orthogonality of \(a\) and
\(c\), is used.

For the function inequality, assume \(0<p<1\), and put
\(q=\kappa_w(p)\). Then \(0<q<1\), so both \(\eta_p\)
and \(\eta_q\) are defined. Since \(\supp(a)=p\) and \(\supp(c)=q\),
we have \(a^{1/2}=pa^{1/2}=a^{1/2}p\) and
\(c^{1/2}=qc^{1/2}=c^{1/2}q\). For \(x\in\D\),
\(0\le pxp\le\norm{pxp}p\), and hence
\[
 \begin{aligned}
 \tau(ax)&=\tau(a^{1/2}xa^{1/2})
 =\tau(a^{1/2}pxpa^{1/2})\\
 &\le\norm{pxp}\,\tau(a).
 \end{aligned}
\]
Similarly, \(\tau(cx)\le\norm{qxq}\,\tau(c)\).
Since \(\tau(a),\tau(c)\ge0\) and
\(\tau(a)+\tau(c)=\tau(w)=1\), we obtain
\[
 \begin{aligned}
 1=\varphi(x)=\tau(wx)
 &=\tau(ax)+\tau(cx)\\
 &\le\tau(a)\norm{pxp}+\tau(c)\norm{qxq}\\
 &\le\max\{\norm{pxp},\norm{qxq}\}.
 \end{aligned}
\]
The two compression norms are positive because \(x\) is positive
and invertible and \(p,q\ne0\). Thus
\[
 \max\{\eta_p(x),\eta_q(x)\}
 =\log\max\{\norm{pxp},\norm{qxq}\}\ge0.
\]
This proves \eqref{eq:cover} for \(0<p<1\).
\end{proof}

\begin{lemma}\label{lem:projection-partners}
For \(0<p<1\), one has
\[
 \eta_p\bowtie\eta_{\kappa_w(p)}.
\]
\end{lemma}
\begin{proof}
Put \(q=\kappa_w(p)\). By Lemma~\ref{lem:kappa}, \(q\in\M\)
and \(0<q<1\). Lemma~\ref{lem:collapse}, applied to \(p\) and
\(q\), gives \(\eta_p,\eta_q\in\BB_1(\D)\).
Since \(0<p<1\), equation~\eqref{eq:cover} gives
\[
 \max\{\eta_p(x),\eta_q(x)\}\ge0\qquad(x\in\D).
\]
This is the first partner condition.

For the second condition, put \(\alpha=\varphi(p)\in(0,1)\), and
use the elements from Lemma~\ref{lem:collapse},
\[
 z_t=tp+\frac{1-\alpha t}{1-\alpha}(1-p),\qquad 0<t<1.
\]
They belong to \(\D\) and satisfy
\(\norm{z_t}\le(1-\alpha)^{-1}\).
Choose \(t_n=1/(n+1)\) for \(n\ge1\), and put \(x_n=z_{t_n}\).
Since \(px_np=t_np\) and \(p\ne0\),
\[
 \eta_p(x_n)=\log t_n\longrightarrow-\infty.
\]
Compression does not increase norm, so
\[
 \eta_q(x_n)=\log\norm{qx_nq}
 \le\log\norm{x_n}\le\log\frac1{1-\alpha}.
\]
Thus \(\sup_n\eta_q(x_n)<\infty\).

For the third condition, put \(\beta=\varphi(q)\in(0,1)\).
Apply Lemma~\ref{lem:collapse} to \(q\), and define
\[
 y_s=sq+\frac{1-\beta s}{1-\beta}(1-q),\qquad 0<s<1.
\]
Then \(y_s\in\D\) and \(\norm{y_s}\le(1-\beta)^{-1}\).
Choose \(s_n=1/(n+1)\), and put \(y_n=y_{s_n}\).
Since \(qy_nq=s_nq\) and \(q\ne0\),
\[
 \eta_q(y_n)=\log s_n\longrightarrow-\infty,
 \qquad
 \eta_p(y_n)\le\log\norm{y_n}\le\log\frac1{1-\beta}.
\]
This proves the third condition. No identity between \(\beta\)
and \(1-\alpha\) is required. All three conditions of
Definition~\ref{def:partner} hold, so \(\eta_p\bowtie\eta_q\).
\end{proof}

\begin{lemma}\label{lem:elimination}
Under the assumptions of Lemma~\ref{lem:separation}, put
\[
 e=1_{\{1\}}(\pi(A)),\qquad g=1_{\{1\}}(\pi(C))\quad\text{in }\M.
\]
Then
\begin{gather}
 B=D=0,\qquad 0<e<1,\quad 0<g<1,\label{eq:eliminate}\\
 A\ge\iota(e),\qquad C\ge\iota(g),\qquad
 g\ge\kappa_w(e).\label{eq:lower-projections}
\end{gather}
In particular,
\[
 h\ge\eta_e,\qquad k\ge\eta_{\kappa_w(e)}.
\]
\end{lemma}
\begin{proof}
By Lemma~\ref{lem:separation}, write
\[
 \varphi=t\mu+(1-t)\nu,\qquad \mu\in K_A,\quad\nu\in K_C,
\]
omitting a term whose coefficient is zero. Each positive summand is
dominated by \(\varphi\). Lemma~\ref{lem:bounded-density} gives
normality and bounded positive densities \(u,v\in\M_+\) with
\(t\mu=\tau(u\,\cdot)\) and
\((1-t)\nu=\tau(v\,\cdot)\). A zero summand has density zero.
For every \(x\in\M\),
\(\tau((u+v-w)x)=0\). Taking \(x=u+v-w\) and using faithfulness
of \(\tau\) gives
\begin{equation}\label{eq:densities}
 t\mu=\tau(u\,\cdot),\qquad(1-t)\nu=\tau(v\,\cdot),\qquad u+v=w.
\end{equation}

Suppose \(t>0\). The normal extension of \(t\mu\) factors through
\(\pi\). Since \(\mu(A)=1\) and \(\tau(u)=t\),
\[
 \tau(u\pi(A))=t=\tau(u).
\]
Put \(P=1-\pi(A)\ge0\). Traciality gives
\[
 \tau(u^{1/2}Pu^{1/2})=0,
 \qquad
 u^{1/2}Pu^{1/2}=(P^{1/2}u^{1/2})^*(P^{1/2}u^{1/2}).
\]
Faithfulness and the \(C^*\)-identity imply
\(P^{1/2}u^{1/2}=0\), and hence \(Pu^{1/2}=0\).
Thus the closure of \(\operatorname{Ran}u^{1/2}\) is contained in
\(\ker(1-\pi(A))=eH\), so \(\supp(u)\le e\).
If \(t=0\), this inclusion follows from \(u=0\).
The same argument for the other summand gives \(\supp(v)\le g\).

By Proposition~\ref{prop:representation} and
Lemma~\ref{lem:order-limit},
\[
 A\ge\iota(\pi(A)),\qquad C\ge\iota(\pi(C)).
\]
Spectral calculus for the positive contractions \(\pi(A),\pi(C)\)
gives \(\pi(A)\ge e\) and \(\pi(C)\ge g\). Therefore
\[
 A\ge\iota(e),\qquad C\ge\iota(g).
\]
To see the consequence for products, put \(E=\iota(e)\).
Since \(E\le A\le1\),
\(0\le E(1-A)E\le E(1-E)E=0\).
The identity
\(E(1-A)E=((1-A)^{1/2}E)^*((1-A)^{1/2}E)\)
then gives \((1-A)E=0\), so \(AE=E\).
Likewise \(C\iota(g)=\iota(g)\).
The orthogonality relations from Lemma~\ref{lem:separation} and
Proposition~\ref{prop:representation}, together with their adjoints,
give \(BA=BC=DA=DC=0\). Consequently
\[
 B\iota(e)=B\iota(g)=D\iota(e)=D\iota(g)=0.
\]
Since \(eu=u\) and \(gv=v\), we obtain
\(B\iota(u)=B\iota(v)=D\iota(u)=D\iota(v)=0\).
Using \eqref{eq:densities}, this yields
\[
 B\iota(w)=D\iota(w)=0.
\]
The embedding is a unital \(*\)-homomorphism, so
\(\iota(w)^{-1}=\iota(w^{-1})\). Multiplication on the right by
this inverse proves \(B=D=0\).

If \(e=1\), then \(1\ge A\ge\iota(e)=1\), so \(A=1\).
The representation of \(h\), with \(B=0\), becomes
\(h(x)=\log\norm{x}\). For \(x\in\D\),
\(1=\varphi(x)\le\norm{x}\), so \(h(x)\ge0\).
This contradicts Lemma~\ref{lem:almost}, since a Busemann function
is unbounded below. If \(e=0\), then \(u=0\) and \(v=w\).
Invertibility of \(w\) gives \(\supp(v)=1\le g\), hence
\(g=1\) and \(C=1\). The representation of \(k\), with \(D=0\),
gives the same contradiction. Thus \(0<e<1\).
If \(g=1\), the contradiction for \(k\) applies directly.
If \(g=0\), then \(v=0\) and \(u=w\), which forces \(e=1\).
Therefore \(0<g<1\) as well.

In the faithful normal representation used in \eqref{eq:kappa},
let \(\xi\in\ker v\). From \(u+v=w\) and \(eu=u\),
\[
 w\xi=u\xi\in eH.
\]
Hence \(\ker v\subset w^{-1}eH\). Taking orthogonal complements
reverses the inclusion and gives
\[
 \kappa_w(e)H=(w^{-1}eH)^\perp
 \subset(\ker v)^\perp=\supp(v)H.
\]
Thus \(\kappa_w(e)\le\supp(v)\le g\).
This uses the support of \(v\), not an assumption that its range
is closed.

Finally, \(0<e<1\) and Lemma~\ref{lem:kappa} give
\(0<\kappa_w(e)<1\), so both stated projection functions are
defined. For \(x\in\D\), positivity and the \(C^*\)-identity give
\[
 e^{h(x)}=q_A(x)
 \ge\norm{x^{1/2}ex^{1/2}}=\norm{exe}.
\]
Likewise, \(C\ge\iota(g)\ge\iota(\kappa_w(e))\) gives
\[
 e^{k(x)}=q_C(x)
 \ge\norm{x^{1/2}\kappa_w(e)x^{1/2}}
 =\norm{\kappa_w(e)x\kappa_w(e)}.
\]
All these compression norms are positive. Taking logarithms proves
\(h\ge\eta_e\) and \(k\ge\eta_{\kappa_w(e)}\).
\end{proof}

\begin{remark}\label{rem:joins}
To prove \(B=D=0\), we use
\(\iota(u)+\iota(v)=\iota(w)\) in \(\M^{**}\) and multiply
on the right by \(\iota(w)^{-1}\). It does not use an assertion that
\(e\vee g=1\) in \(\M\) implies the same join identity in \(\M^{**}\).
The canonical embedding need not preserve such joins.

There is also a state-space proof of the lifting \(A\ge\iota(e)\).
Every normal state supported on \(e\) takes value \(1\) at \(A\),
by \eqref{eq:normal-extension}. Lemma~\ref{lem:normal-density}
and the weak* closedness of \(K_A\) imply this for every state
supported on \(e\). These states, extended normally to
\(e\M^{**}e=(e\M e)^{**}\), separate its positive elements.
Thus \(e(1-A)e=0\). Positivity gives \((1-A)e=0\), and hence
\(A\ge e\). The order argument in the proof gives the same conclusion
without this density argument.
\end{remark}

\begin{theorem}\label{thm:partners}
If \(h\in\BB_1(\D)\) has a partner, fix a representation \((A,B)\)
as in Proposition~\ref{prop:representation} and put
\(e=1_{\{1\}}(\pi(A))\). Then
\[
 \Pi(h)=\eta_{\kappa_w(e)},\qquad \Pi^2(h)=\eta_e.
\]
In particular,
\begin{equation}\label{eq:recognition}
 \PP_1(\D)=\{\eta_p: p\in\M\text{ is a projection},\ 0<p<1\}.
\end{equation}
\end{theorem}
\begin{proof}
Keep the representation \((A,B)\) of \(h\) fixed, and choose a
partner \(k\) of \(h\). By Lemma~\ref{lem:elimination},
\(B=0\), \(0<e<1\), and \(h\ge\eta_e\).
Put \(q=\kappa_w(e)\) and \(\ell=\eta_q\).
Lemma~\ref{lem:kappa} gives \(0<q<1\), and
Lemma~\ref{lem:collapse} gives \(\ell\in\BB_1(\D)\).
For any partner \(k'\) of \(h\), choose a representation as in
Proposition~\ref{prop:representation} and apply
Lemma~\ref{lem:elimination}, using the same \((A,B)\) for \(h\).
It gives \(k'\ge\eta_{\kappa_w(e)}=\ell\).
Thus \(\ell\) is a common lower bound for all partners of \(h\).

We next check that \(\ell\) is itself a partner. For \(x\in\D\),
Lemma~\ref{lem:kappa} and \(h\ge\eta_e\) give
\[
 \max\{h(x),\ell(x)\}
 \ge\max\{\eta_e(x),\eta_{\kappa_w(e)}(x)\}\ge0.
\]
For the second condition, use a sequence \(x_n\) from that condition
for the chosen pair \(h,k\). Since \(\ell\le k\),
\[
 h(x_n)\longrightarrow-\infty,\qquad
 \sup_n\ell(x_n)\le\sup_n k(x_n)<\infty.
\]
For the third condition, put \(\beta=\varphi(q)\in(0,1)\), and
use Lemma~\ref{lem:collapse} to define
\[
 z_t=tq+\frac{1-\beta t}{1-\beta}(1-q),\qquad 0<t<1.
\]
These elements belong to \(\D\) and satisfy
\(\norm{z_t}\le(1-\beta)^{-1}\) and \(\ell(z_t)=\log t\).
Since \(B=0\) and \(\norm{A}\le1\), the representation of \(h\)
gives
\[
 h(z_t)=\log q_A(z_t)
 \le\log\norm{z_t}\le\log\frac1{1-\beta}.
\]
Taking \(t_n=1/(n+1)\) gives a sequence with
\(\ell(z_{t_n})\to-\infty\) and \(\sup_n h(z_{t_n})<\infty\).
All three partner conditions hold. Since \(\ell\) is itself a
partner and lies below every partner, it is the pointwise least one.
Thus \(\Pi(h)\) exists and
\[
 \Pi(h)=\eta_{\kappa_w(e)}.
\]

Now let \(p\) be any nonzero proper projection.
Lemma~\ref{lem:collapse} gives the representation
\((\iota(p),0)\) of \(\eta_p\), and
Lemma~\ref{lem:projection-partners} supplies a partner.
In this representation,
\(1_{\{1\}}(\pi(\iota(p)))=p\).
The argument just proved therefore gives
\[
 \Pi(\eta_p)=\eta_{\kappa_w(p)}\qquad(0<p<1).
\]
Apply this formula to \(q=\kappa_w(e)\), which is nonzero and
proper. It proves existence of the second least partner and gives
\[
 \Pi^2(h)=\Pi(\eta_q)=\eta_{\kappa_w(q)}
 =\eta_{\kappa_w^2(e)}=\eta_e.
\]
The same formula, applied successively to \(p\) and
\(\kappa_w(p)\), gives existence of both iterates and
\(\Pi^2(\eta_p)=\eta_p\).

To prove \eqref{eq:recognition}, first let \(h\in\PP_1(\D)\).
By definition, its least partner exists, so \(h\) has a partner.
The result above gives \(\Pi^2(h)=\eta_e\) for some \(0<e<1\).
Since the definition also gives \(\Pi^2(h)=h\), we have
\(h=\eta_e\). This proves one inclusion.
Conversely, for every \(0<p<1\), Lemma~\ref{lem:collapse} gives
\(\eta_p\in\BB_1(\D)\), and the preceding computation shows
that both iterates exist and \(\Pi^2(\eta_p)=\eta_p\).
Hence \(\eta_p\in\PP_1(\D)\), proving the reverse inclusion.

No uniqueness of the representation \((A,B)\) was assumed.
For every such representation, the proof identifies the least
partner in the same set of functions. A least element is unique,
so the resulting function \(\Pi(h)\), and then \(\Pi^2(h)\),
is independent of the representation.
\end{proof}

\begin{lemma}\label{lem:finite-gauge}
For \(x,y\in\D\),
\begin{equation}\label{eq:compression-gauge}
 M(x/y)=\sup_{0<p<1}\frac{\norm{pxp}}{\norm{pyp}},
\end{equation}
where the supremum is over the nonzero proper projections of \(\M\).
Equivalently,
\[
 \log M(x/y)=
 \sup_{h\in\PP_1(\D)}\bigl(h(x)-h(y)\bigr).
\]
\end{lemma}
\begin{proof}
Since \(x,y\) are positive and invertible, choose \(m_x,m_y>0\)
with \(x\ge m_x1\) and \(y\ge m_y1\). For every nonzero
projection \(p\),
\[
 \norm{pxp}\ge m_x>0,\qquad \norm{pyp}\ge m_y>0.
\]
Thus every ratio in \eqref{eq:compression-gauge} is defined.
Put \(L=M(x/y)\). By the gauge formula,
\(y^{-1/2}xy^{-1/2}\le L1\), so \(x\le Ly\).
Compression and monotonicity of the norm on positive elements give
\[
 pxp\le L pyp,\qquad
 \frac{\norm{pxp}}{\norm{pyp}}\le L.
\]
Let \(S\) be the supremum of these ratios over \(0<p<1\).
This family is nonempty, as noted in Section~\ref{sec:preliminaries},
and \(0<S\le L<\infty\). If \(x=y\), all ratios and \(L\)
are \(1\), proving \eqref{eq:compression-gauge} in that case.

Suppose \(x\ne y\). If \(L\le1\), then \(x\le y\), while
\(\varphi(y-x)=0\). Faithfulness gives \(x=y\), a contradiction.
Hence \(L>1\). Fix \(1<\lambda<L\). By the definition of the
gauge, \(x\not\le\lambda y\), so \(x-\lambda y\) has a nonzero
positive part. Spectral calculus gives \(\delta>0\) such that
\[
 p=1_{[\delta,\infty)}(x-\lambda y)\ne0.
\]
This projection belongs to \(\M\). If \(p=1\), then
\(x-\lambda y\ge\delta1\), and hence
\[
 1-\lambda=\varphi(x-\lambda y)\ge\delta>0,
\]
a contradiction. Thus \(0<p<1\), so it occurs in the supremum.
The spectral inequality gives
\[
 pxp\ge\lambda pyp+\delta p.
\]
In the corner algebra \(p\M p\), the element \(pyp\) is positive
and the identity is \(p\). Spectral translation therefore gives
\[
 \norm{pxp}\ge\norm{\lambda pyp+\delta p}
 =\lambda\norm{pyp}+\delta.
\]
Consequently
\[
 S\ge\frac{\norm{pxp}}{\norm{pyp}}
 \ge\lambda+\frac{\delta}{\norm{pyp}}>\lambda.
\]
For every \(\lambda\in(1,L)\) such a projection exists; neither
\(p\) nor \(\delta\) needs to be independent of \(\lambda\).
Letting \(\lambda\uparrow L\) gives \(S\ge L\).
Together with the upper bound, this proves
\eqref{eq:compression-gauge}. No attainment of the supremum is needed.

By Theorem~\ref{thm:partners},
\(\PP_1(\D)=\{\eta_p:0<p<1\}\). Hence
\[
 \begin{aligned}
 \sup_{h\in\PP_1(\D)}\bigl(h(x)-h(y)\bigr)
 &=\sup_{0<p<1}\bigl(\log\norm{pxp}-\log\norm{pyp}\bigr)\\
 &=\sup_{0<p<1}\log\frac{\norm{pxp}}{\norm{pyp}}\\
 &=\log\left(\sup_{0<p<1}\frac{\norm{pxp}}{\norm{pyp}}\right)
 =\log M(x/y).
 \end{aligned}
\]
The interchange of logarithm and supremum follows from positivity
of the ratios, their finite positive supremum, and continuity and
monotonicity of the logarithm.
\end{proof}

\section{Recognition in state slices of \texorpdfstring{$B(H)$}{B(H)}}\label{sec:bh}
Throughout this section, \(\M=B(H)\), where \(H\) is separable and
\(\dim H\ge2\). Fix a faithful normal state
\(\varphi(x)=\Tr(Rx)\), with \(R\) positive, injective and trace
class and \(\Tr R=1\). Put
\[
 D_\varphi=D_\varphi(B(H))
 =\{x\in B(H):x>0,\ \varphi(x)=1\}.
\]
We do not require
\(R\) to have a bounded inverse. Inner products are linear in the
first variable. Write \(\theta_v\xi=\langle\xi,v\rangle v\) and
\(p_v=\theta_v/\norm v^2\) for \(v\ne0\).

\begin{lemma}\label{lem:bh-density}
If \(0\le\omega\le\varphi\), then \(\omega\) is normal and there is a
unique positive trace-class operator \(U\) such that
\[
 \omega(x)=\Tr(Ux)\quad(x\in\BH),\qquad 0\le U\le R.
\]
If \(\omega_1+\omega_2=\varphi\) with both summands positive, their
densities satisfy \(U_1+U_2=R\).
\end{lemma}
\begin{proof}
For a bounded increasing net \(0\le x_i\uparrow x\),
\[
 0\le\omega(x)-\omega(x_i)
 =\omega(x-x_i)\le\varphi(x-x_i)\longrightarrow0.
\]
Thus \(\omega\) is normal, by the monotone-net criterion.
No density representation of \(\omega\) is used at this stage.

Put \(Q(v)=\omega(\theta_v)\). The identities for rank-one
operators give
\[
 Q(\lambda v)=|\lambda|^2Q(v),\qquad
 Q(u+v)+Q(u-v)=2Q(u)+2Q(v).
\]
Moreover,
\[
 0\le Q(v)\le\norm{\omega}\,\norm{\theta_v}
 =\norm{\omega}\,\norm v^2.
\]
Thus \(Q\) is a bounded positive quadratic form. Polarization and
the representation theorem for bounded sesquilinear forms give a
unique bounded positive operator \(U\) with
\[
 \langle Uv,v\rangle=Q(v)=\omega(\theta_v)\qquad(v\in H).
\]

Choose an orthonormal basis \((e_j)\), and let \(P_n\) be the
projections onto its first \(n\) vectors. In finite dimension take
\(P_n=I\) once \(n\ge\dim H\). Normality of \(\omega\) gives
\[
 \sum_j\langle Ue_j,e_j\rangle
 =\lim_n\omega(P_n)=\omega(I)<\infty.
\]
Since
\(\sum_j\norm{U^{1/2}e_j}^2
 =\sum_j\langle Ue_j,e_j\rangle\), the operator \(U^{1/2}\)
is Hilbert--Schmidt. Its product
\(U=(U^{1/2})^*U^{1/2}\) is trace class, and
\(\Tr U=\omega(I)\).

For \(u,v\in H\), write
\(\theta_{u,v}\xi=\langle\xi,v\rangle u\).
Polarization of the equality on \(\theta_v\) gives
\[
 \omega(\theta_{u,v})=\langle Uu,v\rangle
 =\Tr(U\theta_{u,v}).
\]
Finite-rank operators are finite linear combinations of these
rank-one operators. Hence \(\omega(x)=\Tr(Ux)\) on all
finite-rank operators.

We verify normality of \(\rho_U(x)=\Tr(Ux)\) independently.
The spectral decomposition of the positive trace-class operator
\(U\) gives orthonormal vectors \(f_j\) and numbers
\(\lambda_j\ge0\), with \(\sum_j\lambda_j=\Tr U<\infty\), such that
\[
 \rho_U(x)=\sum_j\lambda_j\langle xf_j,f_j\rangle.
\]
The series is absolutely convergent for bounded \(x\), since each
term has absolute value at most \(\lambda_j\norm{x}\).
For a bounded increasing net \(0\le z_i\uparrow z\),
\[
 0\le\sum_{j>N}\lambda_j\langle(z-z_i)f_j,f_j\rangle
 \le\norm z\sum_{j>N}\lambda_j.
\]
Given \(\varepsilon>0\), first choose \(N\) so that this upper
bound is less than \(\varepsilon/2\). For this fixed \(N\),
normality of the finitely many vector functionals gives
\[
 \sum_{j\le N}\lambda_j\langle(z-z_i)f_j,f_j\rangle
 <\varepsilon/2
\]
for all sufficiently large \(i\). Thus \(\rho_U(z_i)\uparrow\rho_U(z)\),
so \(\rho_U\) is normal. For a finite spectral sum the tail is zero;
if \(U=0\) the assertion is immediate.

Now fix \(x\ge0\). The operators
\(x_n=x^{1/2}P_nx^{1/2}\) have finite rank and satisfy
\(0\le x_n\uparrow x\). By normality of both functionals,
\[
 \omega(x)=\lim_n\omega(x_n)
 =\lim_n\Tr(Ux_n)=\Tr(Ux).
\]
Decomposing selfadjoint operators into positive and negative parts,
and then arbitrary operators into real and imaginary parts, proves
the equality on \(B(H)\). No norm density of the finite-rank
operators in \(B(H)\) is assumed.

For every \(v\in H\), domination gives
\[
 \langle Uv,v\rangle=\omega(\theta_v)
 \le\varphi(\theta_v)=\Tr(R\theta_v)=\langle Rv,v\rangle.
\]
Hence \(U\le R\) by the quadratic-form criterion for the operator
order. This does not require a bounded inverse for \(R\).
If another positive trace-class operator \(V\) gives the same
functional, rank-one evaluation gives
\(\langle(U-V)v,v\rangle=0\) for every \(v\).
Polarization yields \(U=V\).
Finally, if \(\omega_1+\omega_2=\varphi\) with both summands
positive, each is dominated by \(\varphi\) and has a density as
above. Evaluation at \(\theta_v\) gives
\[
 \langle(U_1+U_2-R)v,v\rangle=0\qquad(v\in H).
\]
Polarization again yields \(U_1+U_2=R\).
\end{proof}

\begin{lemma}\label{lem:lower}
Let \(h\bowtie k\), with representations \((A,B)\) and \((C,D)\)
as in Lemma~\ref{lem:separation}. Put
\[
 e=1_{\{1\}}(\pi(A)),\qquad g=1_{\{1\}}(\pi(C))\quad\text{in }\BH.
\]
There are positive trace-class operators \(U,V\) such that
\begin{equation}\label{eq:lower-density}
 U+V=R,\qquad \supp(U)\le e,\qquad \supp(V)\le g.
\end{equation}
Moreover, \(0<e<I\), \(0<g<I\), and
\begin{equation}\label{eq:lower-functions}
 h\ge\eta_e,\qquad k\ge\eta_g.
\end{equation}
\end{lemma}
\begin{proof}
By Lemma~\ref{lem:separation}, write
\[
 \varphi=t\mu+(1-t)\nu,\qquad \mu\in K_A,\quad\nu\in K_C,
\]
omitting a term with zero coefficient. Each positive summand is
dominated by \(\varphi\). Lemma~\ref{lem:bh-density} gives normality
and positive trace-class densities \(U,V\), with
\[
 t\mu(x)=\Tr(Ux),\qquad (1-t)\nu(x)=\Tr(Vx),
 \qquad U+V=R.
\]
A zero summand has density zero.

Suppose \(t>0\). Since \(\mu(A)=1\), the canonical extension
satisfies \(\widehat{t\mu}(A)=t\). Normality of \(t\mu\) gives
\(\widehat{t\mu}=(t\mu)\circ\pi\). Evaluation at \(A\) and at
the identity therefore gives
\[
 \Tr(U\pi(A))=t=\Tr U.
\]
Put \(P=I-\pi(A)\ge0\). Then \(\Tr(UP)=0\).
The operator \(U^{1/2}\) is Hilbert--Schmidt. Thus
\(U^{1/2}PU^{1/2}\) is positive and trace class, and cyclicity for
products of Hilbert--Schmidt operators gives
\[
 \Tr(U^{1/2}PU^{1/2})=\Tr(UP)=0.
\]
Since
\[
 U^{1/2}PU^{1/2}
 =(P^{1/2}U^{1/2})^*(P^{1/2}U^{1/2}),
\]
we have \(\norm{P^{1/2}U^{1/2}}_2^2=0\), where
\(\norm{\cdot}_2\) is the Hilbert--Schmidt norm.
Hence \(P^{1/2}U^{1/2}=0\), and then \(PU^{1/2}=0\).
It follows that
\[
 \supp(U)H=\overline{\operatorname{Ran}U^{1/2}}
 \subset\ker(I-\pi(A))=eH.
\]
Thus \(\supp(U)\le e\). If \(t=0\), this follows from \(U=0\).
The same argument gives \(\supp(V)\le g\).
No closed-range assumption on \(U\) or \(V\) is needed.

The representations in Proposition~\ref{prop:representation},
constructed using Lemma~\ref{lem:order-limit}, satisfy
\[
 A\ge\iota(\pi(A)),\qquad C\ge\iota(\pi(C)).
\]
Since \(\pi(A),\pi(C)\) are positive contractions, spectral
calculus gives \(\pi(A)\ge e\) and \(\pi(C)\ge g\).
Consequently
\[
 A\ge\iota(e),\qquad C\ge\iota(g).
\]
This uses no normality of the canonical embedding \(\iota\).

If \(e=I\), then \(1\ge A\ge\iota(I)=1\), so \(A=1\).
The relation \(AB=0\) gives \(B=0\) in this case. Hence
\(h(x)=\log\norm{x}\) on \(\D\).
Since \(1=\varphi(x)\le\norm{x}\), this function is nonnegative,
contrary to Lemma~\ref{lem:almost}. Thus \(e<I\).
If \(g=I\), the same argument uses \(C=1\), \(CD=0\), and
\(D=0\) to contradict the unboundedness below of \(k\).
Thus \(g<I\) as well.
If \(e=0\), the support inclusion gives \(U=0\), and \(V=R\).
Injectivity of \(R\) implies
\[
 \supp(R)H=(\ker R)^\perp=H.
\]
Therefore \(I=\supp(V)\le g\), a contradiction.
If \(g=0\), then \(V=0\), \(U=R\), and
\(I=\supp(U)\le e\), again a contradiction.
We conclude that \(0<e<I\) and \(0<g<I\).
Only injectivity of \(R\), not a bounded inverse, was used.

Both \(\eta_e\) and \(\eta_g\) are now defined, and belong to
\(\BB_1(\D)\) by Lemma~\ref{lem:collapse}.
For \(x\in\D\), the representation and the order inequality give
\[
 \begin{aligned}
 e^{h(x)}
 &=\max\{q_A(x),q_B(x^{-1})\}\\
 &\ge q_A(x)\ge\norm{x^{1/2}ex^{1/2}}=\norm{exe}.
 \end{aligned}
\]
Similarly,
\[
 \begin{aligned}
 e^{k(x)}
 &=\max\{q_C(x),q_D(x^{-1})\}\\
 &\ge q_C(x)\ge\norm{x^{1/2}gx^{1/2}}=\norm{gxg}.
 \end{aligned}
\]
The last equalities follow from the \(C^*\)-identity.
The compression norms are positive, since \(x\) is positive and
invertible and \(e,g\ne0\). Taking logarithms proves
\(h\ge\eta_e\) and \(k\ge\eta_g\).
No general conclusion \(B=D=0\) is used.
\end{proof}

We do not require \(B=D=0\) in this argument. We use only
\eqref{eq:lower-density} and \eqref{eq:lower-functions}.

\subsection{Least partners and minimal functions}
\begin{lemma}\label{lem:rank-one-pair}
Let \(0\ne w\in H\), and put \(p=p_{Rw}\), \(q=I-p_w\). Then
\[
 \eta_p\bowtie\eta_q,\qquad
 \Pi(\eta_p)=\eta_q,\qquad \Pi(\eta_q)=\eta_p.
\]
In particular, both functions belong to \(\PP_1(\D)\).
\end{lemma}
\begin{proof}
Since \(R\) is positive and injective,
\(d=\langle Rw,w\rangle=\norm{R^{1/2}w}^2>0\).
Put
\[
 U_0=\frac{\theta_{Rw}}{d},\qquad V_0=R-U_0.
\]
The operator \(U_0\) is positive and has rank one. For
\(z=R^{1/2}w\), the rank-one formula gives
\(R^{1/2}p_zR^{1/2}=\theta_{Rw}/\norm z^2=U_0\).
Consequently,
\begin{equation}\label{eq:rank-one-remainder}
 V_0=R^{1/2}(I-p_{R^{1/2}w})R^{1/2}\ge0.
\end{equation}
Both \(U_0\) and \(V_0\) are trace class, and
\(U_0+V_0=R\). Write \(L=(I-p_z)R^{1/2}\). Then \(V_0=L^*L\),
so
\[
 \begin{aligned}
 V_0\xi=0
 &\quad\Longleftrightarrow\quad L\xi=0\\
 &\quad\Longleftrightarrow\quad R^{1/2}\xi\in\C R^{1/2}w\\
 &\quad\Longleftrightarrow\quad \xi\in\C w.
 \end{aligned}
\]
The last equivalence uses injectivity of \(R^{1/2}\).
Thus \(\ker V_0=\C w\), and
\[
 \supp(U_0)=p_{Rw}=p,\qquad
 \supp(V_0)=I-p_w=q.
\]
Since \(Rw\ne0\), \(w\ne0\), and \(\dim H\ge2\), both
\(p,q\) are nonzero proper projections.
Lemma~\ref{lem:collapse} therefore gives
\(\eta_p,\eta_q\in\BB_1(\D)\).

For \(x\in\D\), the support identities imply
\[
 \Tr(U_0x)=\Tr(U_0^{1/2}pxpU_0^{1/2})
 \le\Tr(U_0)\norm{pxp}.
\]
Similarly, \(\Tr(V_0x)\le\Tr(V_0)\norm{qxq}\).
Both trace coefficients are nonnegative and their sum is
\(\Tr R=1\). Hence
\[
 \begin{aligned}
 1=\varphi(x)&=\Tr(U_0x)+\Tr(V_0x)\\
 &\le\Tr(U_0)\norm{pxp}+\Tr(V_0)\norm{qxq}\\
 &\le\max\{\norm{pxp},\norm{qxq}\}.
 \end{aligned}
\]
Taking logarithms proves the first partner condition.
For the second, put \(\alpha=\varphi(p)\in(0,1)\), and use
Lemma~\ref{lem:collapse} with
\[
 x_n=t_np+\frac{1-\alpha t_n}{1-\alpha}(I-p),
 \qquad t_n=\frac1{n+1},\quad n\ge1.
\]
Then \(x_n\in\D\),
\(\eta_p(x_n)=\log t_n\to-\infty\), and
\[
 \eta_q(x_n)\le\log\norm{x_n}\le\log\frac1{1-\alpha}.
\]
For the third, put \(\beta=\varphi(q)\in(0,1)\), and take
\[
 y_n=s_nq+\frac{1-\beta s_n}{1-\beta}(I-q),
 \qquad s_n=\frac1{n+1}.
\]
Again Lemma~\ref{lem:collapse} gives \(y_n\in\D\),
\(\eta_q(y_n)=\log s_n\to-\infty\), and
\[
 \eta_p(y_n)\le\log\norm{y_n}\le\log\frac1{1-\beta}.
\]
Thus \(\eta_p\bowtie\eta_q\). No orthogonality of \(p,q\) is assumed.

Let \(k\) be any partner of \(\eta_p\). Apply
Lemma~\ref{lem:lower}, using the representation
\((A,B)=(\iota(p),0)\) for \(\eta_p\).
Its first spectral projection is \(p\). We obtain
\[
 U+V=R,\qquad \supp(U)\le p,\qquad
 \supp(V)\le g<I,\qquad k\ge\eta_g.
\]
For every \(\xi\in g^\perp H\), the support inclusion gives
\(V\xi=0\), and hence
\[
 R\xi=U\xi\in pH=\C Rw.
\]
Thus \(R\xi=cRw\) for some scalar \(c\). Injectivity of \(R\)
gives \(\xi=cw\), so \(g^\perp H\subset\C w\).
Since \(g<I\), this subspace is nonzero, and therefore
\(g^\perp H=\C w\). It follows that \(g=I-p_w=q\) and
\(k\ge\eta_q\). The function \(\eta_q\) is itself a partner,
as proved above, so it is the least partner. Hence
\(\Pi(\eta_p)=\eta_q\).

Now let \(k\) be any partner of \(\eta_q\). Apply
Lemma~\ref{lem:lower} with the representation
\((A,B)=(\iota(q),0)\) for \(\eta_q\). It gives
\[
 U+V=R,\qquad \supp(U)\le q,\qquad
 \supp(V)\le g<I,\qquad k\ge\eta_g.
\]
Since \(U=Uq\) and \(qw=0\), we have \(Uw=0\). Thus
\[
 Rw=Vw\in gH.
\]
As \(Rw\ne0\), this implies \(p=p_{Rw}\le g\).
Lemma~\ref{lem:projection-order} gives
\(k\ge\eta_g\ge\eta_p\).
The partner relation is symmetric, so \(\eta_p\) is itself a partner
of \(\eta_q\). It is therefore the least partner, and
\(\Pi(\eta_q)=\eta_p\).
Both iterates now exist and satisfy
\[
 \Pi^2(\eta_p)=\eta_p,\qquad \Pi^2(\eta_q)=\eta_q.
\]
Since both functions are Busemann functions, Definition~\ref{def:partner}
gives \(\eta_p,\eta_q\in\PP_1(\D)\).
\end{proof}

\begin{lemma}\label{lem:rank-one-lower}
Every Busemann function on \(\D\) which has a partner dominates
\(\eta_{p_{Rw}}\) for some \(0\ne w\in H\).
\end{lemma}
\begin{proof}
Let \(h\in\BB_1(\D)\) have a partner \(k\). Choose representations
as in Proposition~\ref{prop:representation}, and apply
Lemma~\ref{lem:lower}. We obtain positive trace-class operators
\(U,V\) and projections \(e,g\) such that
\[
 U+V=R,\qquad \supp(U)\le e,\qquad \supp(V)\le g,
 \qquad 0<e<I,\quad 0<g<I,
\]
and \(h\ge\eta_e\).
Since \(g<I\), the subspace \(g^\perp H\) is nonzero.
Choose \(0\ne w\in g^\perp H\).
The support inclusions give \(V=Vg\) and \(U=eU\).
Thus \(Vw=Vgw=0\), and
\[
 Rw=(U+V)w=Uw=eUw\in eH.
\]
Injectivity of \(R\) and \(w\ne0\) imply \(Rw\ne0\).
Therefore the projection \(p_{Rw}\) onto \(\C Rw\) is defined,
and \(\C Rw\subset eH\) gives \(p_{Rw}\le e\).
Since \(\dim H\ge2\), \(p_{Rw}\) is a nonzero proper projection.
The same is true of \(e\), so Lemma~\ref{lem:projection-order}
applies and gives \(\eta_{p_{Rw}}\le\eta_e\).
Together with the lower bound from Lemma~\ref{lem:lower}, this yields
\[
 h\ge\eta_e\ge\eta_{p_{Rw}}.
\]
This argument requires neither a least partner nor a bounded inverse
of \(R\).
\end{proof}

\begin{theorem}\label{thm:minimal}
The pointwise minimal elements of \(\PP_1(\D)\) are exactly
\begin{equation}\label{eq:minimal}
 \RR_1(\D)=\{\eta_{p_v}:0\ne v\in\ran R\}.
\end{equation}
\end{theorem}
\begin{proof}
First let \(0\ne v\in\ran R\). Choose \(w\in H\) with
\(Rw=v\). Then \(w\ne0\), and Lemma~\ref{lem:rank-one-pair}
applied to this vector gives
\[
 \eta_{p_v}=\eta_{p_{Rw}}\in\PP_1(\D).
\]
This choice uses membership in \(\ran R\), not a bounded inverse
of \(R\). Thus every function on the right of \eqref{eq:minimal}
belongs to \(\PP_1(\D)\).

Let \(h\in\RR_1(\D)\). By definition, \(h\in\PP_1(\D)\)
and is minimal there in the pointwise order.
Its least partner \(\Pi(h)\) exists and is a partner of \(h\).
Lemma~\ref{lem:rank-one-lower} therefore gives a nonzero vector
\(w\in H\) such that
\[
 \eta_{p_{Rw}}\le h.
\]
Put \(v=Rw\). Injectivity of \(R\) gives \(v\ne0\), and
\(v\in\ran R\). By the first paragraph,
\(\eta_{p_v}\in\PP_1(\D)\). Minimality of \(h\) within this set
now gives \(h=\eta_{p_v}\). This proves one inclusion in
\eqref{eq:minimal}.

Conversely, fix \(0\ne v\in\ran R\), and put \(p=p_v\).
We have already proved \(\eta_p\in\PP_1(\D)\).
Let \(h\in\PP_1(\D)\) satisfy \(h\le\eta_p\).
Again \(h\) has a partner, so Lemma~\ref{lem:rank-one-lower}
gives \(0\ne w'\in H\) and a rank-one projection
\(q=p_{Rw'}\) with
\[
 \eta_q\le h\le\eta_p.
\]
Both \(p\) and \(q\) are nonzero proper projections, since
\(\dim H\ge2\). Lemma~\ref{lem:projection-order} gives \(q\le p\).
Their ranges are one-dimensional, so this inclusion forces \(q=p\).
The displayed inequalities then give \(h=\eta_p\) pointwise.
Thus \(\eta_p\) is minimal in \(\PP_1(\D)\), which proves the
reverse inclusion.

The argument uses the lower-bound lemma for arbitrary elements of
\(\PP_1(\D)\); it does not assume that all such elements are
projection functions. Minimality is throughout relative to
\(\PP_1(\D)\), as in Definition~\ref{def:partner} and the notation
following it.
\end{proof}

\begin{corollary}\label{cor:partner-range}
A rank-one projection function \(\eta_p\) has a partner if and only if
\(pH\subset\ran R\).
\end{corollary}
\begin{proof}
Let \(p\) be a rank-one projection. Since \(\dim H\ge2\),
\(0<p<I\), and Lemma~\ref{lem:collapse} gives
\(\eta_p\in\BB_1(\D)\).

Suppose first that \(pH\subset\ran R\). Choose a nonzero vector
\(v\in pH\). There is \(w\in H\) with \(Rw=v\), and
\(w\ne0\) since \(v\ne0\). The space \(pH\) is one-dimensional,
so \(p=p_v=p_{Rw}\).
Lemma~\ref{lem:rank-one-pair} applied to this \(w\) gives
\[
 \eta_p\bowtie\eta_{I-p_w}.
\]
Thus \(\eta_p\) has a partner. Choosing a preimage of this particular
\(v\) requires no bounded inverse of \(R\).

Conversely, suppose that \(\eta_p\) has a partner.
Lemma~\ref{lem:rank-one-lower} gives \(0\ne w\in H\) such that
\[
 \eta_{p_{Rw}}\le\eta_p.
\]
Put \(v=Rw\). Injectivity of \(R\) gives \(v\ne0\).
Both \(p_v\) and \(p\) are nonzero proper projections, so
Lemma~\ref{lem:projection-order} gives \(p_v\le p\).
Since both ranges are one-dimensional, \(p_v=p\).
Therefore
\[
 pH=\C v=\C Rw\subset\ran R:
\]
every vector \(cv\) equals \(R(cw)\).
This proves necessity. The inclusion is in the actual range
\(\ran R\), not just its closure; no closed-range assumption is used.
\end{proof}

In infinite dimension, \(\ran R\) is dense but is not all of \(H\).
Indeed, a compact injective operator cannot be onto an infinite-dimensional
Hilbert space: a bounded inverse would make the identity compact.
Thus some rank-one projection functions have no partner. Theorem~\ref{thm:minimal}
uses the minimal elements that do exist. It makes no assertion that all
Busemann functions have least partners, or that all elements of
\(\PP_1(\D)\) are projection functions.

\begin{lemma}\label{lem:bh-gauge}
For \(x,y\in\D\),
\begin{equation}\label{eq:gauge-recovery}
 \log M(x/y)=
 \sup_{h\in\RR_1(\D)}\bigl(h(x)-h(y)\bigr).
\end{equation}
\end{lemma}
\begin{proof}
Fix \(x,y\in\D\), and choose \(m_x,m_y>0\) such that
\(x\ge m_xI\) and \(y\ge m_yI\). For \(v\ne0\), put
\[
 F(v)=\frac{\langle xv,v\rangle}{\langle yv,v\rangle}.
\]
The denominator is positive. On the unit sphere,
\[
 0<\frac{m_x}{\norm y}\le F(v)\le\frac{\norm x}{m_y}<\infty.
\]
The quotient is invariant under multiplication of \(v\) by a
nonzero scalar. For \(\lambda>0\), the quadratic-form criterion
for positive operators gives
\[
 \begin{aligned}
 x\le\lambda y
 &\quad\Longleftrightarrow\quad
 \langle xv,v\rangle\le\lambda\langle yv,v\rangle
 \text{ for every }v\in H\\
 &\quad\Longleftrightarrow\quad
 F(v)\le\lambda\text{ for every }v\ne0.
 \end{aligned}
\]
Taking the infimum of these positive upper bounds yields
\[
 M(x/y)=\sup_{0\ne v\in H}F(v).
\]

Since \(R=R^*\) and \(\ker R=0\),
\[
 (\ran R)^\perp=\ker R^*=\{0\},\qquad
 \overline{\ran R}=H.
\]
Let \(v\) be any unit vector. Choose \(u_n\in\ran R\) with
\(u_n\to v\) in norm. For sufficiently large \(n\), \(u_n\ne0\).
Then \(v_n=u_n/\norm{u_n}\) belongs to \(\ran R\), has norm one,
and converges to \(v\). Membership is preserved because \(\ran R\)
is a linear subspace; it need not be closed.
The maps \(v\mapsto\langle xv,v\rangle\) and
\(v\mapsto\langle yv,v\rangle\) are norm continuous, and on the
unit sphere the denominator is at least \(m_y\). Thus
\(F(v_n)\to F(v)\).
Every value on the unit sphere is therefore a limit of values on
unit vectors in \(\ran R\). The reverse inclusion of the sets of
vectors is immediate, so
\[
 M(x/y)=\sup_{0\ne v\in\ran R}F(v).
\]
This uses density of the range, not a bounded inverse of \(R\).

For \(v\ne0\), direct compression gives
\[
 p_vxp_v=\frac{\langle xv,v\rangle}{\norm v^2}p_v,
 \qquad
 p_vyp_v=\frac{\langle yv,v\rangle}{\norm v^2}p_v.
\]
Both coefficients are positive and \(\norm{p_v}=1\). Consequently
\[
 \frac{\norm{p_vxp_v}}{\norm{p_vyp_v}}=F(v),\qquad
 \eta_{p_v}(x)-\eta_{p_v}(y)=\log F(v).
\]
By Theorem~\ref{thm:minimal}, the functions
\(\eta_{p_v}\) with \(0\ne v\in\ran R\) are exactly
\(\RR_1(\D)\). Hence
\[
 \begin{aligned}
 \sup_{h\in\RR_1(\D)}\bigl(h(x)-h(y)\bigr)
 &=\sup_{0\ne v\in\ran R}\log F(v)\\
 &=\log\left(\sup_{0\ne v\in\ran R}F(v)\right)
 =\log M(x/y).
 \end{aligned}
\]
The exchange of logarithm and supremum is justified by the finite
positive supremum and continuity and monotonicity of the logarithm.
The proof does not require the supremum to be attained.
\end{proof}

\section{Change of base point and gauge preservation}\label{sec:recovery}
\begin{lemma}\label{lem:base-change}
Let \(\N\ne\C1\) be a von Neumann algebra with a faithful normal
state \(\psi\), and let \(b\in D_\psi(\N)\). Put
\[
 \psi_b(z)=\psi(b^{1/2}zb^{1/2}),\qquad
 C_b(y)=b^{-1/2}yb^{-1/2}.
\]
Then \(\psi_b\) is a faithful normal state. The map \(C_b\) is a
surjective Thompson isometry from \(D_\psi\) onto \(D_{\psi_b}\),
preserves both directed gauges, and takes \(b\) to \(1\).
If \(\psi=\sigma\) is a normalized trace on a finite factor, then
\(\psi_b(z)=\sigma(bz)\) has bounded invertible density \(b\)
with respect to \(\sigma\).
If \(\N=B(H)\) and \(\psi(z)=\Tr(Sz)\), where \(S\) is the
density operator of \(\psi\), then \(\psi_b\) has injective
trace-class density \(S_b=b^{1/2}Sb^{1/2}\).
\end{lemma}
\begin{proof}
Since \(b\) is positive and invertible, \(b^{1/2}\) and
\(b^{-1/2}\) belong to \(\N\). Put
\[
 L_b(z)=b^{1/2}zb^{1/2}.
\]
The maps \(L_b\) and \(C_b\) are inverse complex linear maps.
They preserve adjoints and positivity. Thus they are inverse
order isomorphisms on the selfadjoint part of \(\N\).
They also map the positive invertible cone onto itself.
Indeed, for \(z>0\),
\[
 L_b(z)^{-1}=b^{-1/2}z^{-1}b^{-1/2},
\]
and the corresponding assertion for \(C_b\) follows by
interchanging \(b^{1/2}\) and \(b^{-1/2}\).

The functional \(\psi_b=\psi\circ L_b\) is positive, and
\(\psi_b(1)=\psi(b)=1\). Hence it is a state.
If \(z\ge0\) and \(\psi_b(z)=0\), faithfulness of \(\psi\)
gives \(L_b(z)=0\), and applying \(C_b\) gives \(z=0\).
Thus \(\psi_b\) is faithful.
To check normality, let \(0\le z_i\uparrow z\) be a bounded
increasing net in \(\N\). Since \(L_b\) is an order
isomorphism, \(L_b(z)\) is the least upper bound of
\(L_b(z_i)\). More explicitly, if a selfadjoint element \(a\)
is an upper bound of all \(L_b(z_i)\), then
\(C_b(a)\ge z_i\) for every \(i\), so \(C_b(a)\ge z\)
and \(a\ge L_b(z)\).
Normality of \(\psi\) therefore gives
\[
 \psi_b(z_i)=\psi(L_b(z_i))
 \uparrow\psi(L_b(z))=\psi_b(z).
\]
This proves normality of \(\psi_b\).

For \(y\in D_\psi\), positivity and invertibility of \(C_b(y)\)
and the identity
\[
 \psi_b(C_b(y))=\psi(y)=1
\]
show that \(C_b(y)\in D_{\psi_b}\).
Conversely, if \(z\in D_{\psi_b}\), then \(L_b(z)>0\) and
\(\psi(L_b(z))=\psi_b(z)=1\). Thus \(L_b(z)\in D_\psi\),
and \(C_b(L_b(z))=z\). Hence the restriction of \(C_b\)
is a bijection between the stated slices, with inverse \(L_b\).
Direct multiplication gives \(C_b(b)=1\).

For any \(y_1,y_2>0\) and \(\lambda>0\), the two order
isomorphisms give
\[
 y_1\le\lambda y_2
 \quad\Longleftrightarrow\quad
 C_b(y_1)\le\lambda C_b(y_2).
\]
Thus the sets of admissible \(\lambda\) in the definitions
of the two gauges are equal, and
\[
 M_\N(C_b(y_1)/C_b(y_2))=M_\N(y_1/y_2).
\]
Interchanging \(y_1\) and \(y_2\) gives the reverse gauge.
The formula for the Thompson distance now proves that \(C_b\)
is a Thompson isometry on the whole cone, and hence on the
two slices. This argument does not use any extension theorem.

If \(\psi=\sigma\) is the normalized trace on a finite factor,
traciality gives, for every \(z\in\N\),
\[
 \psi_b(z)=\sigma(b^{1/2}zb^{1/2})=\sigma(bz).
\]
The density \(b\) is bounded and invertible because it belongs
to the positive invertible cone of \(\N\), and
\(\sigma(b)=1\) because \(b\in D_\sigma\).

Finally, suppose that \(\N=B(H)\) and
\(\psi(z)=\Tr(Sz)\). The trace-class operators form a
two-sided ideal in \(B(H)\). Thus
\(S_b=b^{1/2}Sb^{1/2}\) is trace class, and it is positive
since
\[
 S_b=(S^{1/2}b^{1/2})^*(S^{1/2}b^{1/2}).
\]
Cyclicity of the trace for a trace-class operator and a bounded
operator gives, for every \(z\in B(H)\),
\[
 \begin{aligned}
 \psi_b(z)
 &=\Tr(Sb^{1/2}zb^{1/2})\\
 &=\Tr(b^{1/2}Sb^{1/2}z)=\Tr(S_bz).
 \end{aligned}
\]
In particular,
\(\Tr(S_b)=\Tr(Sb)=\psi(b)=1\).
If \(\langle S_bv,v\rangle=0\), then
\[
 0=\langle S_bv,v\rangle
   =\norm{S^{1/2}b^{1/2}v}^2.
\]
Since \(S\) is injective, so is \(S^{1/2}\); since
\(b^{1/2}\) is invertible, this implies \(v=0\).
Hence \(S_b\) is injective. No bounded inverse of \(S\) or
\(S_b\) is required.
\end{proof}

\begin{proposition}\label{prop:gauge-preservation}
The directed gauge is preserved by every surjective Thompson isometry
in Theorem~\ref{thm:finite} or Theorem~\ref{thm:bh}.
\end{proposition}
\begin{proof}
Let \(f:D_\varphi(\M)\to D_\psi(\N)\) be a surjective
Thompson isometry under the hypotheses of either stated theorem.
In the finite-factor case, \(\varphi=\tau\) and \(\psi=\sigma\)
are the normalized faithful normal traces. In the \(B(H)\)
case, \(\varphi\) and \(\psi\) are faithful normal states.
Only these hypotheses on \(f\) are used below.

Since \(\varphi(1)=1\), the element \(1\) belongs to the source
slice. Put \(b=f(1)\). Then \(b>0\) and \(\psi(b)=1\).
Define \(\psi_b\) and \(C_b\) as in
Lemma~\ref{lem:base-change}, and put
\[
 X=D_\varphi(\M),\qquad Y=D_{\psi_b}(\N),\qquad
 g=C_b\circ f.
\]
That lemma shows that \(g:X\to Y\) is a surjective Thompson
isometry. Moreover,
\[
 g(1)=C_b(b)=1,\qquad \psi_b(1)=1.
\]
Thus the source and target have the same chosen base point \(1\).
We do not assume that \(f(1)=1\).

We check the hypotheses for gauge recovery on both slices.
In the finite-factor case, the state \(\tau\) has density \(1\)
with respect to \(\tau\), while
\[
 \psi_b(z)=\sigma(bz),\qquad \sigma(b)=1.
\]
Both densities \(1\) and \(b\) are bounded, positive and
invertible. Hence Theorem~\ref{thm:partners} and
Lemma~\ref{lem:finite-gauge} apply to \(X\) and \(Y\).
In this case put
\[
 \mathcal F_X=\PP_1(X),\qquad \mathcal F_Y=\PP_1(Y).
\]
In the \(B(H)\) case, write
\(\varphi(z)=\Tr(Rz)\) and \(\psi(z)=\Tr(Sz)\).
The operators \(R\) and \(S\) are positive, injective and
trace class, with trace one. By Lemma~\ref{lem:base-change},
the density of \(\psi_b\) is
\[
 S_b=b^{1/2}Sb^{1/2}.
\]
It has these same properties. Thus Theorem~\ref{thm:minimal}
and Lemma~\ref{lem:bh-gauge} apply to both slices. In this
case put
\[
 \mathcal F_X=\RR_1(X),\qquad \mathcal F_Y=\RR_1(Y).
\]
No bounded inverse of \(R\), \(S\) or \(S_b\) is needed.
The family in the finite-factor case is \(\PP_1\); the family
in the \(B(H)\) case is its set \(\RR_1\) of minimal elements.
These are the respective families in the two gauge formulas.

In either case, Lemma~\ref{lem:invariance} gives the bijection
\[
 \Lambda:\mathcal F_X\longrightarrow\mathcal F_Y,\qquad
 \Lambda h=h\circ g^{-1}.
\]
Its inverse is \(k\mapsto k\circ g\). In particular, every
\(k\in\mathcal F_Y\) is \(\Lambda h\) for some
\(h\in\mathcal F_X\), and
\[
 (\Lambda h)(g(x))-(\Lambda h)(g(y))=h(x)-h(y)
 \qquad(x,y\in X).
\]
The two sets of values in the suprema below are therefore
equal. Applying the appropriate gauge formula first on \(Y\)
and then on \(X\), we obtain
\[
 \begin{aligned}
 \log M_\N(g(x)/g(y))
 &=\sup_{k\in\mathcal F_Y}
       \bigl(k(g(x))-k(g(y))\bigr)\\
 &=\sup_{h\in\mathcal F_X}\bigl(h(x)-h(y)\bigr)\\
 &=\log M_\M(x/y).
 \end{aligned}
\]
All gauges here are finite and positive because their arguments
are positive and invertible. Exponentiating gives
\(M_\N(g(x)/g(y))=M_\M(x/y)\).

Finally, Lemma~\ref{lem:base-change} gives
\[
 M_\N(f(x)/f(y))
 =M_\N(C_b(f(x))/C_b(f(y)))
 =M_\N(g(x)/g(y))
 =M_\M(x/y).
\]
This holds for every ordered pair \(x,y\in X\).
Interchanging them also gives
\(M_\N(f(y)/f(x))=M_\M(y/x)\).
Thus both directed gauges are preserved by \(f\).
The proof uses only the preceding metric constructions and gauge
formulas, not an extension of \(f\) or a classification of cone
isometries.
\end{proof}

\begin{remark}
At the base point \(b\), the family is transported by congruence
before compression. For example, in the finite-factor case its
functions are
\[
 y\longmapsto\log\norm{p b^{-1/2}yb^{-1/2}p},\qquad0<p<1.
\]
They vanish at \(b\). They are not replaced by
\(\log\norm{pyp}-\log\norm{pbp}\). Subtracting a constant alone
does not identify the family selected by the partner relation at a
new base point.
\end{remark}

\section{Extension and the Jordan representation}\label{sec:extension}
The next lemmas use a von Neumann algebra different from \(\C1\)
and a faithful normal state, as in Section~\ref{sec:preliminaries}.

\begin{lemma}\label{lem:distance-separation}
If \(a,c\in\M_+^\circ\) and
\[
 \dT(a,x)=\dT(c,x)\qquad(x\in\D),
\]
then \(a=c\).
\end{lemma}
\begin{proof}
Fix a nonzero proper projection \(p\in\M\) and take the path
\(z_t\in\D\) from Lemma~\ref{lem:collapse}.
The hypothesis therefore gives
\[
 \dT(a,z_t)+\log t=\dT(c,z_t)+\log t
 \qquad(0<t<1).
\]
Equation~\eqref{eq:profile-limit} applies to every positive
invertible element of \(\M\), not only to elements of \(\D\).
Applying it separately to \(a\) and \(c\) and letting \(t\downarrow0\)
gives
\[
 \log\norm{pap}=\log\norm{pcp}.
\]
Both compression norms are positive, so exponentiation yields
\begin{equation*}
 \norm{pap}=\norm{pcp}\qquad(0<p<1).
\end{equation*}
No interchange of a limit and a supremum is used here.

Suppose that \(a\ne c\), and put \(d=a-c\).
The selfadjoint element \(d\) is nonzero, so at least one of
its positive and negative parts is nonzero. The hypothesis
and the compression equalities are symmetric in \(a,c\).
After interchanging them if necessary, we may therefore assume
that the positive part of \(d\) is nonzero.
The spectral theorem gives \(\delta>0\) such that
\[
 q=1_{[\delta,\infty)}(d)\ne0.
\]
This spectral projection belongs to the von Neumann algebra
\(\M\), and \(qdq\ge\delta q\).

If \(q\ne1\), take \(p=q\). Then \(0<p<1\) and
\(pdp\ge\delta p\).
If \(q=1\), spectral calculus gives \(d\ge\delta1\).
Choose any nonzero proper projection \(p\in\M\).
Such a projection exists because \(\M\ne\C1\): there is a
nonscalar selfadjoint element of \(\M\), and a spectral cut
strictly between two points of its spectrum gives a nonzero
proper spectral projection in \(\M\).
Compressing \(d\ge\delta1\) by this \(p\) again gives
\(pdp\ge\delta p\).
Thus in either case a nonzero proper projection \(p\) satisfies
\[
 pap\ge pcp+\delta p.
\]

Now work in the corner \(C^*\)-algebra \(p\M p\), whose
identity is \(p\). Its norm is the norm inherited from \(\M\).
The element \(pcp\) is positive, so spectral translation and
monotonicity of the norm on positive elements give
\[
 \norm{pap}\ge\norm{pcp+\delta p}
 =\norm{pcp}+\delta.
\]
This contradicts \(\norm{pap}=\norm{pcp}\) for the same
nonzero proper projection. Hence \(a=c\).
The argument uses only the distances to points of \(\D\)
and the preceding collapse formula.
\end{proof}

\begin{lemma}\label{lem:jordan-normal}
Every Jordan \(*\)-isomorphism \(J:\M\to\N\) between von Neumann
algebras is unital, is an order isomorphism, and is normal.
\end{lemma}
\begin{proof}
By a Jordan \(*\)-isomorphism we mean a complex linear
bijection which preserves squares and adjoints. We do not
assume at the outset that it preserves the identity or is
continuous. Polarizing the identity for squares gives
\[
 J(a\circ c)=J(a)\circ J(c),\qquad a\circ c=(ac+ca)/2.
\]
Since \(1\circ x=x\), it follows that
\[
 J(1)\circ J(x)=J(x)\qquad(x\in\M).
\]
Surjectivity provides \(x\in\M\) with \(J(x)=1_\N\).
Substituting this \(x\) gives \(J(1)\circ1_\N=1_\N\), so
\(J(1)=1_\N\).
The inverse map is also complex linear and preserves squares
and adjoints, as follows by applying \(J^{-1}\) to the
corresponding identities for \(J\).

If \(a\ge0\), its positive square root belongs to \(\M\).
Since \(J(a^{1/2})\) is selfadjoint,
\[
 J(a)=J((a^{1/2})^2)=J(a^{1/2})^2\ge0.
\]
The same argument for \(J^{-1}\) shows that both maps are
positive. They map the selfadjoint parts onto one another,
and linearity therefore gives
\[
 a\le c\quad\Longleftrightarrow\quad J(a)\le J(c)
 \qquad(a,c\in\M_{\rm sa}).
\]
Thus \(J\) is an order isomorphism.

For selfadjoint \(a\), the order-unit formula is
\[
 \norm a=\inf\{t\ge0:-t1\le a\le t1\}.
\]
Unitality and the order equivalence show that this set of
\(t\)'s is unchanged after applying \(J\). Hence
\(\norm{J(a)}=\norm a\) for \(a\in\M_{\rm sa}\).
For arbitrary \(x=a+ic\), where
\(a=(x+x^*)/2\) and \(c=(x-x^*)/(2i)\), we have
\(\norm a,\norm c\le\norm x\). Consequently
\[
 \norm{J(x)}\le\norm{J(a)}+\norm{J(c)}
 \le2\norm x.
\]
This proves boundedness of \(J\) without any continuity
assumption. The same argument proves boundedness of \(J^{-1}\).

Let \(0\le a_i\uparrow a\) be a bounded increasing net in \(\M\),
where \(a\) denotes its supremum. Order preservation shows that
\(J(a_i)\) is increasing and bounded above by \(J(a)\).
If \(d\in\N_{\rm sa}\) is any upper bound of all \(J(a_i)\),
then \(J^{-1}(d)\ge a_i\) for every \(i\).
The defining property of the supremum gives
\(J^{-1}(d)\ge a\), and hence \(d\ge J(a)\).
Thus
\[
 J(a_i)\uparrow J(a).
\]
This is an order argument; weak* continuity has not been used.

For completeness, this upper-bound property also gives the
usual weak* formulation of normality.
If \(\omega\) is a normal positive functional on \(\N\), then
\(\omega\circ J\) is a bounded positive functional, and
\[
 (\omega\circ J)(a_i)=\omega(J(a_i))
 \uparrow\omega(J(a))=(\omega\circ J)(a).
\]
The monotone-net criterion for normal positive functionals
therefore implies that \(\omega\circ J\) belongs to \(\M_*\).
We use here the standard equivalent descriptions of normal
positive functionals on a von Neumann algebra; see
\cite[Chapter~III, Corollary~3.11 and Definition~3.13, pp.~136--137]{Takesaki}.

Every \(\omega\in\N_*\) is a complex linear combination of
normal positive functionals. Indeed, its real and imaginary
hermitian parts belong to \(\N_*\), and the positive and
negative parts in the Jordan decomposition of a normal
hermitian functional are again normal; see
\cite[Chapter~III, Theorem~4.2(ii), p.~140]{Takesaki}.
This fact concerns the predual of \(\N\) alone and does not
assume normality of \(J\).
It follows that
\[
 J_*:\N_*\longrightarrow\M_*,
 \qquad J_*(\omega)=\omega\circ J
\]
is well defined, linear and bounded, with
\(\norm{J_*(\omega)}\le\norm J\,\norm\omega\).
If \(x_i\to x\) in \(\sigma(\M,\M_*)\), then, for every
\(\omega\in\N_*\),
\[
 \omega(J(x_i))=J_*(\omega)(x_i)
 \longrightarrow J_*(\omega)(x)=\omega(J(x)).
\]
Hence \(J\) is weak* continuous, and thus normal.
Applying the same argument to \(J^{-1}\) gives all the
corresponding assertions for the inverse.
\end{proof}

\begin{proposition}\label{prop:extension}
Let \(\M,\N\ne\C1\) be von Neumann algebras with faithful normal
states \(\varphi,\psi\). Suppose that a surjective map
\(f:D_\varphi(\M)\to D_\psi(\N)\) preserves the directed gauge.
Then
\begin{equation}\label{eq:extension}
 F(a)=\varphi(a)f\!\left(\frac a{\varphi(a)}\right)
 \qquad(a\in\M_+^\circ)
\end{equation}
is a surjective Thompson isometry and the only distance-preserving
extension of \(f\). It satisfies \(\psi(F(a))=\varphi(a)\).
With \(b=f(1)\), there is a unique normal Jordan \(*\)-isomorphism
\(J:\M\to\N\) such that
\[
 F(a)=b^{1/2}J(a)b^{1/2},\qquad
 \psi(b^{1/2}J(x)b^{1/2})=\varphi(x)\quad(x\in\M).
\]
Conversely, a positive invertible \(b\) and a Jordan
\(*\)-isomorphism satisfying this state identity give such a slice
isometry by restriction.
\end{proposition}
\begin{proof}
We first construct the extension, without using a classification
of cone isometries.
If \(a\in\M_+^\circ\), choose \(m>0\) with \(a\ge m1\).
Then \(t=\varphi(a)\ge m>0\), and \(x=a/t\) is positive
and invertible with \(\varphi(x)=1\).
Thus \eqref{eq:extension} defines a positive invertible element
\(F(a)=t f(x)\) of \(\N\).
The gauge hypothesis holds for both ordered pairs \(x,y\)
and \(y,x\) in the source slice. It therefore implies
\[
 \dT(f(x),f(y))=\dT(x,y).
\]
In particular, \(f\) is injective. Together with the assumed
surjectivity, this makes \(f\) a bijection of the slices.

For positive invertible \(a,c\in\M\), put
\[
 t=\varphi(a),\qquad s=\varphi(c),\qquad
 x=a/t,\qquad y=c/s.
\]
Both \(s,t\) are strictly positive. Scalar homogeneity of the
gauge follows directly from its order definition:
\[
 M(\alpha u/\beta v)=\frac{\alpha}{\beta}M(u/v)
 \qquad(\alpha,\beta>0).
\]
Using this identity and the gauge preservation of \(f\), we get
\[
 \begin{aligned}
 M_\N(F(a)/F(c))
 &=\frac ts M_\N(f(x)/f(y))\\
 &=\frac ts M_\M(x/y)
 =M_\M(a/c).
 \end{aligned}
\]
Interchanging \(a,c\) gives the reverse gauge. The Thompson
distance formula now shows that \(F\) is distance preserving
on the entire positive invertible cone.
For \(x\in D_\varphi\), its defining formula gives \(F(x)=f(x)\).
Also,
\[
 \psi(F(a))=t\psi(f(x))=t=\varphi(a).
\]
Thus \(F\) extends \(f\) and preserves the values of the states.

To prove surjectivity on the cone, let \(c\in\N_+^\circ\).
Set \(s=\psi(c)>0\) and \(y=c/s\in D_\psi\).
Since \(f\) is bijective, the element \(x=f^{-1}(y)\) is
defined and belongs to \(D_\varphi\). Put \(G(c)=sx\).
Then \(\varphi(G(c))=s\), so
\[
 F(G(c))=s f(x)=s y=c.
\]
For \(a=tx\) as above, the state identity gives
\(\psi(F(a))=t\), and hence
\[
 G(F(a))=t f^{-1}(F(a)/t)
 =t f^{-1}(f(x))=a.
\]
Consequently \(G\) is the inverse of \(F\), and \(F\) is
surjective.

We next prove uniqueness, still without using a classification
theorem. Let \(E:\M_+^\circ\to\N_+^\circ\) be any
distance-preserving extension of \(f\).
Fix \(a\in\M_+^\circ\). For every \(x\in D_\varphi\),
\[
 \begin{aligned}
 \dT(E(a),f(x))
 &=\dT(E(a),E(x))=\dT(a,x)\\
 &=\dT(F(a),F(x))=\dT(F(a),f(x)).
 \end{aligned}
\]
Since \(f(D_\varphi)=D_\psi\), the two positive invertible
elements \(E(a)\) and \(F(a)\) have the same distance to every
point of \(D_\psi\).
The target algebra is different from \(\C1\) and its state
\(\psi\) is faithful and normal. Lemma~\ref{lem:distance-separation}
therefore applies in the target algebra and gives \(E(a)=F(a)\).
As \(a\) was arbitrary, \(E=F\).
This argument requires neither surjectivity nor homogeneity of
the competing extension \(E\).

We can now apply \cite[Theorem~9]{HM}.
The algebras \(\M,\N\) are unital complex \(C^*\)-algebras,
and we have already proved that \(F\) is a surjective Thompson
isometry between their entire positive invertible cones.
These are the hypotheses of that theorem; no trace assumption
or condition \(F(1)=1\) is needed.
Writing \(b=F(1)=f(1)\), it gives a central projection
\(z\in\N\) and a Jordan \(*\)-isomorphism \(J:\M\to\N\) with
\[
 F(a)=b^{1/2}
       \bigl[zJ(a)+(1-z)J(a^{-1})\bigr]b^{1/2}
 \qquad(a\in\M_+^\circ).
\]
The theorem supplies the Jordan \(*\)-isomorphism; we have not
assumed one in constructing \(F\).
Lemma~\ref{lem:jordan-normal} shows that \(J\) is unital and
normal.

The defining formula for \(F\) also gives positive homogeneity.
Indeed, for \(r>0\),
\[
 F(ra)=r\varphi(a)
       f\!\left(\frac{ra}{r\varphi(a)}\right)=rF(a).
\]
In particular, \(F(r1)=rb\).
Since \(J(1)=1\) and \(J\) is complex linear, the classified
formula at \(r1\), followed by multiplication on both sides
by \(b^{-1/2}\), gives
\[
 r1=rz+r^{-1}(1-z).
\]
Subtracting \(r1=rz+r(1-z)\) yields
\((r^{-1}-r)(1-z)=0\).
Taking, for example, \(r=2\) proves \(z=1\).
Thus the inverse branch in the classification is absent, and
\[
 F(a)=b^{1/2}J(a)b^{1/2}
 \qquad(a\in\M_+^\circ).
\]

The already proved state identity for \(F\) now reads
\[
 \psi(b^{1/2}J(a)b^{1/2})=\varphi(a)
 \qquad(a\in\M_+^\circ).
\]
Both sides are complex linear in \(a\), and the cone spans \(\M\)
over \(\C\), as noted in Section~\ref{sec:preliminaries}. The
identity therefore holds for every \(x\in\M\).

The element \(b\) is determined by \(f\), namely \(b=f(1)\).
For this fixed \(b\), the representation determines
\[
 J(a)=b^{-1/2}F(a)b^{-1/2}
 \qquad(a\in\M_+^\circ).
\]
The same spanning property gives uniqueness of \(J\).

Conversely, let \(b\in\N_+^\circ\) and a Jordan
\(*\)-isomorphism \(J:\M\to\N\) satisfy the stated state
identity. Define \(L(x)=b^{1/2}J(x)b^{1/2}\) on \(\M\).
By Lemma~\ref{lem:jordan-normal} and the inverse congruence,
\(L\) is a complex linear order isomorphism.
It maps the positive invertible cone onto the target cone.
To see this from order alone, \(a>0\) satisfies \(a\ge m1\)
for some \(m>0\), so \(J(a)\ge m1\); applying the same
argument to \(J^{-1}\) proves the assertion for its inverse.
Congruence and its inverse also preserve positive
invertibility, as in Lemma~\ref{lem:base-change}.

For \(a,c>0\) and \(\lambda>0\), linearity and the order
equivalence give
\[
 a\le\lambda c
 \quad\Longleftrightarrow\quad L(a)\le\lambda L(c).
\]
Thus \(L\) preserves both gauges and the Thompson distance
on the cones. If \(x\in D_\varphi\), the state identity gives
\(\psi(L(x))=\varphi(x)=1\), so \(L(x)\in D_\psi\).
Conversely, if \(y\in D_\psi\), its inverse image
\(x=L^{-1}(y)\) is positive and invertible, and
\(\varphi(x)=\psi(L(x))=\psi(y)=1\).
Hence the restriction of \(L\) maps \(D_\varphi\) onto
\(D_\psi\) and preserves the directed gauge, as required.
\end{proof}

\begin{lemma}\label{lem:jordan-trace}
Let \(J:\M\to\N\) be a Jordan \(*\)-isomorphism between finite
factors with normalized faithful normal traces \(\tau,\sigma\).
Then \(J\) is unital and normal, and
\[
 \sigma(J(x))=\tau(x)\qquad(x\in\M).
\]
\end{lemma}
\begin{proof}
Lemma~\ref{lem:jordan-normal} shows that \(J\) is unital,
positive and normal, with positive inverse. Put
\(\psi=\sigma\circ J\).
This is a positive linear functional with
\(\psi(1)=\sigma(1)=1\), so it is a state.
It is faithful: if \(a\ge0\) and \(\psi(a)=0\), faithfulness
of \(\sigma\) gives \(J(a)=0\), and injectivity of \(J\)
then gives \(a=0\).
It is also normal. Indeed, for a bounded increasing net
\(0\le a_i\uparrow a\), Lemma~\ref{lem:jordan-normal} and
normality of \(\sigma\) give
\[
 \psi(a_i)=\sigma(J(a_i))
 \uparrow\sigma(J(a))=\psi(a).
\]
It remains to prove traciality. We do not assume that \(J\)
is multiplicative.

In any associative algebra, with \(a\circ x=(ax+xa)/2\),
expansion gives
\[
 a\circ(a\circ x)=\frac{a^2x+2axa+xa^2}{4},
 \qquad
 axa=2a\circ(a\circ x)-a^2\circ x.
\]
Since \(J\) preserves Jordan products and squares, applying
\(J\) to the second identity yields
\[
 \begin{aligned}
 J(axa)
 &=2J(a)\circ(J(a)\circ J(x))-J(a)^2\circ J(x)\\
 &=J(a)J(x)J(a).
 \end{aligned}
\]
This holds for every \(a,x\in\M\) and uses no preservation
of ordinary products.

Let \(s\in\M\) be a symmetry, that is,
\(s=s^*\) and \(s^2=1\).
Then \(J(s)\) is selfadjoint and
\(J(s)^2=J(1)=1\), so \(J(s)\) is also a symmetry.
The preceding identity and traciality of \(\sigma\) imply
\[
 \begin{aligned}
 \psi(sxs)
 &=\sigma(J(s)J(x)J(s))\\
 &=\sigma(J(x)J(s)^2)
 =\sigma(J(x))=\psi(x)
 \qquad(x\in\M).
 \end{aligned}
\]

Fix a projection \(q\in\M\) and \(x\in\M\), and put \(s=2q-1\).
Then \(s\) is a symmetry, \(sq=qs=q\), and
\(s(1-q)=(1-q)s=-(1-q)\).
For \(y=qx(1-q)\) these relations give \(sys=-y\).
Consequently \(\psi(y)=\psi(sys)=-\psi(y)\), and hence
\(\psi(qx(1-q))=0\).
The same computation for \(y=(1-q)xq\) gives
\(\psi((1-q)xq)=0\).
Decomposing the two products now yields
\[
 \begin{aligned}
 \psi(qx)&=\psi(qxq)+\psi(qx(1-q))=\psi(qxq),\\
 \psi(xq)&=\psi(qxq)+\psi((1-q)xq)=\psi(qxq).
 \end{aligned}
\]
Thus \(\psi(qx)=\psi(xq)\) for every projection \(q\) and
every \(x\in\M\).

Let \(a=a^*\in\M\). By the spectral theorem in the von
Neumann algebra \(\M\), choose finite Borel partitions
\((I_{n,j})_j\) of its spectrum into sets of diameter at most
\(1/n\), and real numbers \(t_{n,j}\in I_{n,j}\).
The spectral projections
\(q_{n,j}=1_{I_{n,j}}(a)\) belong to \(\M\).
Borel functional calculus gives
\[
 a_n=\sum_j t_{n,j}q_{n,j},\qquad
 \norm{a-a_n}\le1/n.
\]
By the projection identity and linearity,
\(\psi(a_nx)=\psi(xa_n)\) for every \(n\).
Since \(\psi\) is a bounded functional of norm one,
\[
 \begin{aligned}
 |\psi(ax)-\psi(xa)|
 &\le|\psi((a-a_n)x)|+|\psi(x(a_n-a))|\\
 &\le2\norm{a-a_n}\norm x\longrightarrow0.
 \end{aligned}
\]
Hence \(\psi(ax)=\psi(xa)\) for selfadjoint \(a\) and arbitrary
\(x\). Writing an arbitrary \(a\) as the sum of its real
part and \(i\) times its imaginary part proves the same
identity for all \(a,x\in\M\).
Thus \(\psi\) is a normalized faithful normal trace.

A finite factor has a unique normalized normal tracial state;
see \cite[Chapter~V, Corollary~2.32, p.~329]{Takesaki}.
Applying this standard uniqueness result
on the source factor \(\M\) to \(\psi\) and \(\tau\) gives
\(\sigma\circ J=\psi=\tau\).
The factor assumption enters at this last uniqueness step.
No trace-preserving property of \(J\) was used in proving
that \(\psi\) is tracial.
\end{proof}

\begin{proof}[Proof of Theorem~\ref{thm:finite}]
The normalized faithful normal traces \(\tau,\sigma\) are
faithful normal states. Proposition~\ref{prop:gauge-preservation}
applies to the assumed surjective slice isometry and gives
\[
 M_\N(f(x)/f(y))=M_\M(x/y)
 \qquad(x,y\in D_\tau(\M)).
\]
Thus \(f\) satisfies the hypotheses of
Proposition~\ref{prop:extension}, with
\(\varphi=\tau\) and \(\psi=\sigma\).
The algebras are different from \(\C1\), as that proposition
requires. It follows that the map \(F\) in
\eqref{eq:finite-extension} is a surjective Thompson isometry,
extends \(f\), and is the only distance-preserving extension
to the cones, even without surjectivity of a competing extension.
Moreover, with \(b=f(1)>0\), that proposition gives
\[
 F(a)=b^{1/2}J(a)b^{1/2},\qquad
 \sigma(F(a))=\tau(a)\quad(a\in\M_+^\circ),
\]
for a unique normal Jordan \(*\)-isomorphism \(J:\M\to\N\).

We prove that \(b=1\).
Since the algebras are finite factors and the traces are
normalized, Lemma~\ref{lem:jordan-trace} gives
\(\sigma(J(x))=\tau(x)\) for every \(x\in\M\).
For positive invertible \(a\), traciality of \(\sigma\)
and the state identity for \(F\) therefore give
\[
 \begin{aligned}
 \sigma(bJ(a))
 &=\sigma(b^{1/2}J(a)b^{1/2})\\
 &=\sigma(F(a))=\tau(a)=\sigma(J(a)).
 \end{aligned}
\]
No commutation of \(b\) and \(J(a)\) is needed for the
first equality.

By Lemma~\ref{lem:jordan-normal}, \(J\) is a unital order
isomorphism. It maps \(\M_+^\circ\) onto \(\N_+^\circ\):
a bound \(a\ge m1\) is carried to \(J(a)\ge m1\),
and the same argument applies to \(J^{-1}\).
Consequently, as \(a\) ranges over \(\M_+^\circ\),
\(y=J(a)\) ranges over all of \(\N_+^\circ\), and
\[
 \sigma((b-1)y)=0\qquad(y\in\N_+^\circ).
\]
The cone spans \(\N_{\sa}\) over \(\R\), so by linearity
\(\sigma((b-1)h)=0\) for every \(h=h^*\in\N\).
In particular, \(h=b-1\) is allowed, since \(b\) is positive
and hence selfadjoint. We obtain
\[
 \sigma((b-1)^2)=0.
\]
The square is positive, so faithfulness of \(\sigma\) gives
\((b-1)^2=0\). As \(b-1\) is selfadjoint, the \(C^*\)-identity
then gives \(\norm{b-1}^2=\norm{(b-1)^2}=0\).
Thus \(b=1\).
The argument uses the identities against every positive
invertible \(y\), not merely the scalar equality \(\sigma(b)=1\).

It follows that \(F(a)=J(a)\) for all \(a\in\M_+^\circ\),
and hence \(f=J|_{D_\tau}\) and \(f(1)=J(1)=1\).
The trace identity \(\sigma\circ J=\tau\) has already been proved.
Uniqueness of the distance-preserving cone extension is the
conclusion of Proposition~\ref{prop:extension}.
If another Jordan \(*\)-isomorphism has the same restriction
\(F\) to the cone, it agrees with \(J\) on the complex linear
span of the cone, which is all of \(\M\).

The slice is convex by Section~\ref{sec:preliminaries}.
For \(x,y\in D_\tau\) and \(0\le t\le1\), linearity of \(J\) gives
\[
 f(tx+(1-t)y)=t f(x)+(1-t)f(y).
\]
Hence \(f\) is affine, completing the proof.
\end{proof}

\begin{proof}[Proof of Theorem~\ref{thm:bh}]
The algebra \(B(H)\) is a von Neumann algebra different
from \(\C I\), since \(\dim H\ge2\). The given
\(\varphi,\psi\) are faithful normal states.
Proposition~\ref{prop:gauge-preservation} applies to \(f\)
and gives
\[
 M(f(x)/f(y))=M(x/y)\qquad(x,y\in D_\varphi).
\]
We may therefore apply Proposition~\ref{prop:extension}
with \(\M=\N=B(H)\) and these states.
Its extension formula is exactly \eqref{eq:bh-extension}.
It proves that \(F\) is a surjective Thompson isometry
on the entire positive invertible cone, that \(F|_{D_\varphi}=f\),
and that
\[
 \psi(F(a))=\varphi(a)\qquad(a\in B(H)_+^\circ).
\]
It also proves uniqueness among all distance-preserving
extensions, including those which are not assumed to be
surjective or positively homogeneous.

Put \(b=f(I)=F(I)\). This is positive and invertible,
and \(\psi(b)=1\), because \(I\in D_\varphi\) and
\(f(I)\in D_\psi\).
The same proposition provides a unique normal Jordan
\(*\)-isomorphism from \(B(H)\) onto \(B(H)\).
It is a Jordan \(*\)-automorphism, which we denote by \(J\).
The proposition gives
\[
 F(a)=b^{1/2}J(a)b^{1/2}\qquad(a>0)
\]
and, on the whole algebra,
\[
 \psi(b^{1/2}J(x)b^{1/2})=\varphi(x)
 \qquad(x\in B(H)).
\]
These are \eqref{eq:bh-jordan} and \eqref{eq:state-condition}.
The slice is convex, and \(f\) is the restriction of the complex
linear map \(x\mapsto b^{1/2}J(x)b^{1/2}\). Hence \(f\) is affine.
Here \(b\) is fixed by \(f\), and
\(J(a)=b^{-1/2}F(a)b^{-1/2}\) on the cone.
Uniqueness of \(F\) and the complex linear span of that cone
therefore also give uniqueness of \(J\).
Normality follows from Lemma~\ref{lem:jordan-normal};
it is not an additional assumption on \(f\).

For the converse, suppose that \(b>0\) and a Jordan
\(*\)-automorphism \(J\) satisfy \eqref{eq:state-condition}.
Define
\[
 L(x)=b^{1/2}J(x)b^{1/2}\qquad(x\in B(H)).
\]
The converse part of Proposition~\ref{prop:extension}
shows that \(L\) maps the positive invertible cone onto itself
and preserves both gauges and the Thompson distance.
The state identity gives \(\psi(L(x))=1\) for \(x\in D_\varphi\),
so its restriction maps \(D_\varphi\) into \(D_\psi\).
For \(y\in D_\psi\), the element \(x=L^{-1}(y)\) is positive
and invertible, and the same identity gives
\(\varphi(x)=\psi(y)=1\). Thus this restriction is onto.
It is the required surjective Thompson isometry of the slices.

The identity at \(x=I\) gives \(\psi(b)=1\), and unitality
of \(J\) gives \(L(I)=b\). Moreover, linearity shows that
the homogeneous extension of this restriction is \(L\):
\[
 \varphi(a)L\!\left(\frac{a}{\varphi(a)}\right)=L(a)
 \qquad(a>0).
\]
Proposition~\ref{prop:extension} also gives uniqueness of this
extension. Its proof required faithful normal states, not
tracial states, so all these conclusions apply to the states
in the present theorem.
\end{proof}

\section{Consequences and examples}\label{sec:consequences}
\begin{corollary}\label{cor:hilbert}
Every slice isometry in Theorem~\ref{thm:finite} or
Theorem~\ref{thm:bh} preserves the Hilbert projective distance
\[
 \dH(x,y)=\log\bigl(M(x/y)M(y/x)\bigr).
\]
\end{corollary}
\begin{proof}
Write \(f:D_\varphi(\M)\to D_\psi(\N)\) for the
surjective slice isometry in either theorem. In the
finite-factor case the states are \(\varphi=\tau\) and
\(\psi=\sigma\); in the \(B(H)\) case both algebras are
\(B(H)\).
Fix \(x,y\in D_\varphi(\M)\).
All four elements \(x,y,f(x),f(y)\) are positive and
invertible, so their directed gauges are finite and strictly
positive.

The gauge assertion of Theorem~\ref{thm:finite} or
Theorem~\ref{thm:bh}, applied to the ordered pair \((x,y)\),
gives
\[
 M_\N(f(x)/f(y))=M_\M(x/y).
\]
Applying the same assertion to \((y,x)\) gives separately
\[
 M_\N(f(y)/f(x))=M_\M(y/x).
\]
Multiplying these positive equalities and taking logarithms,
we obtain
\[
 \begin{aligned}
 \dH(f(x),f(y))
 &=\log\bigl(M_\N(f(x)/f(y))M_\N(f(y)/f(x))\bigr)\\
 &=\log\bigl(M_\M(x/y)M_\M(y/x)\bigr)\\
 &=\dH(x,y).
 \end{aligned}
\]
Thus \(f\) preserves the stated Hilbert projective distance.

We also spell out its meaning on the slices.
For \(x,y>0\), put \(\alpha=M_\M(x/y)\) and
\(\beta=M_\M(y/x)\).
The gauge formula gives \(x\le\alpha y\) and \(y\le\beta x\).
Hence \(x\le\alpha\beta x\), and invertibility of \(x\)
implies \(\alpha\beta\ge1\).
If \(\dH(x,y)=0\), then \(\alpha\beta=1\).
The two order inequalities now give
\[
 x\le\alpha y\le\alpha\beta x=x,
\]
so \(x=\alpha y\).
Conversely, if \(x=r y\) with \(r>0\), the two gauges are
\(r\) and \(r^{-1}\), so \(\dH(x,y)=0\).
Thus zero projective distance on the cone means that the
elements lie on the same positive ray.
If both belong to \(D_\varphi\), applying \(\varphi\) to
\(x=\alpha y\) yields \(1=\alpha\), so \(x=y\).
The same argument applies to \(D_\psi\).
Therefore no distinct points of either slice are identified
by this distance.

The preservation calculation uses the two directed gauge
equalities already proved in the main theorems; it makes no
assumption about an isometry of Hilbert geometries.
\end{proof}

\begin{remark}\label{rem:boundary}
The density spaces \(D_\tau(\M)\) and \(D_\sigma(\N)\) consist
of bounded positive invertible elements. The weighted slices used in
the construction have densities \(w\in\M_+^\circ\)
with respect to the normalized trace. These densities suffice
for the change of base point because \(f(1)\) belongs to
\(D_\sigma(\N)\).

For the following boundary extension, assume the finite-factor
hypotheses of Theorem~\ref{thm:finite}. That theorem gives a
Jordan \(*\)-isomorphism \(J:\M\to\N\) such that
\(f=J|_{D_\tau}\) and \(\sigma\circ J=\tau\).
Put
\[
 \overline D_\tau(\M)=\{a\in\M:a\ge0,\ \tau(a)=1\},\qquad
 \overline D_\sigma(\N)=\{c\in\N:c\ge0,\ \sigma(c)=1\}.
\]
All elements of these sets are bounded operators, but
invertibility is not required.

These sets are the norm closures of the respective slices.
Indeed, positivity is norm closed and \(\tau\) is norm
continuous, so the norm closure of \(D_\tau\) is contained in
\(\overline D_\tau\).
Conversely, if \(a\in\overline D_\tau\) and \(\varepsilon>0\),
define
\[
 a_\varepsilon=\frac{a+\varepsilon1}{1+\varepsilon}.
\]
It satisfies
\[
 a_\varepsilon\ge\frac{\varepsilon}{1+\varepsilon}1>0,
 \qquad
 \tau(a_\varepsilon)
 =\frac{\tau(a)+\varepsilon\tau(1)}{1+\varepsilon}=1.
\]
Thus \(a_\varepsilon\in D_\tau\). Moreover,
\[
 a_\varepsilon-a
 =\frac{\varepsilon}{1+\varepsilon}(1-a),\qquad
 \norm{a_\varepsilon-a}
 \le\frac{\varepsilon}{1+\varepsilon}(1+\norm a)
 \longrightarrow0.
\]
This proves the reverse inclusion of the closures.
The same argument, using \(\sigma(1)=1\), applies to the
target slice.

Define
\[
 \overline f:\overline D_\tau(\M)\longrightarrow
 \overline D_\sigma(\N),\qquad \overline f(a)=J(a).
\]
This is well defined: positivity of \(J\) gives \(J(a)\ge0\),
and trace preservation gives \(\sigma(J(a))=\tau(a)=1\).
It extends \(f\). It is injective because \(J\) is injective.
If \(c\in\overline D_\sigma\), put \(a=J^{-1}(c)\).
Positivity of \(J^{-1}\) gives \(a\ge0\), and
\(\tau(a)=\sigma(J(a))=\sigma(c)=1\).
Thus \(a\in\overline D_\tau\) and \(\overline f(a)=c\).
Hence \(\overline f\) is onto, with inverse
\(J^{-1}|_{\overline D_\sigma}\).

The two enlarged density sets are convex. Linearity of \(J\)
gives, for \(a,c\in\overline D_\tau\) and \(0\le t\le1\),
\[
 \overline f(ta+(1-t)c)
 =t\overline f(a)+(1-t)\overline f(c).
\]
Thus \(\overline f\) is affine.
Lemma~\ref{lem:jordan-normal} shows that \(J\) and \(J^{-1}\)
are bounded, so \(\overline f\) and its inverse are norm
continuous. In fact, since \(a-c\) is selfadjoint, the
selfadjoint norm equality in that lemma gives
\[
 \norm{\overline f(a)-\overline f(c)}
 =\norm{J(a-c)}=\norm{a-c}.
\]
This last equality concerns the operator norm.

To prove uniqueness, let
\(E:\overline D_\tau\to\overline D_\sigma\) be any
norm-continuous extension of \(f\).
For each fixed \(a\in\overline D_\tau\), the approximants
above satisfy \(a_\varepsilon\to a\) in norm, and therefore
\[
 E(a)=\lim_{\varepsilon\downarrow0}E(a_\varepsilon)
 =\lim_{\varepsilon\downarrow0}f(a_\varepsilon)
 =\lim_{\varepsilon\downarrow0}J(a_\varepsilon)=J(a).
\]
Thus \(E=\overline f\).
No surjectivity or affinity of \(E\) is needed, but norm
continuity is a hypothesis of this uniqueness assertion.
The limits are in operator norm, so this assertion does not
require a Thompson metric on noninvertible elements.

This boundary extension is obtained after the Jordan
representation. The construction of the Thompson isometry
does not use it. Unbounded \(L^1\)-density elements are
outside the scope of these results.

The recognition of projection functions precedes gauge preservation.
Gauge preservation precedes the extension. The construction and
uniqueness of the cone extension use neither an extension to
noninvertible density elements nor a classification of
whole-cone isometries. The final identification with a Jordan
\(*\)-isomorphism uses \cite[Theorem~9]{HM} only after the extension
has been proved to be a surjective Thompson isometry.
Hilbert distance preservation follows from gauge preservation.
\end{remark}

\subsection{Matrix factors}\label{sec:matrices}
We record the consequence of Theorem~\ref{thm:finite} for ordinary
density matrices. Fix \(n\ge2\), and put
\[
 \mathcal P_n=\{A\in M_n(\C):A>0\},\qquad
 \mathcal D_n=\{\rho\in\mathcal P_n:\operatorname{Tr}\rho=1\}.
\]
Here \(\operatorname{Tr}\) is the ordinary matrix trace, and \(I\) is
the identity matrix. Transposition is taken in a fixed orthonormal
basis.

\begin{corollary}\label{cor:matrix}
Every surjective Thompson isometry
\(f:\mathcal D_n\to\mathcal D_n\) has a unique distance-preserving
extension \(F:\mathcal P_n\to\mathcal P_n\). It is given by
\begin{equation}\label{eq:matrix-extension}
 F(A)=(\operatorname{Tr}A)
       f\!\left(\frac{A}{\operatorname{Tr}A}\right).
\end{equation}
The extension is surjective. There is a unitary matrix \(U\) such that
either
\begin{equation}\label{eq:matrix-standard}
 F(A)=UAU^*\quad(A\in\mathcal P_n),
 \qquad\hbox{or}\qquad
 F(A)=UA^{\mathrm T}U^*\quad(A\in\mathcal P_n).
\end{equation}
Conversely, the restrictions of these maps to \(\mathcal D_n\) are
surjective Thompson isometries. In particular, \(f(I/n)=I/n\), and
\(f\) extends affinely to
\(\{\rho\ge0:\operatorname{Tr}\rho=1\}\).
\end{corollary}
\begin{proof}
The normalized faithful normal trace on \(M_n(\C)\) is
\(\tau_n=\operatorname{Tr}/n\), so \(\tau_n(I)=1\).
Thus
\[
 D_{\tau_n}(M_n(\C))
 =\{x>0:\operatorname{Tr}x=n\}=n\mathcal D_n.
\]
Multiplication by \(n\) is a bijection from \(\mathcal D_n\)
onto this slice. For positive invertible \(A,B\) and \(r>0\),
the order definition of the gauge gives
\[
 M(rA/rB)=M(A/B),\qquad \dT(rA,rB)=\dT(A,B).
\]
Hence multiplication by a common positive scalar is a
Thompson isometry. Define
\[
 \widehat f(x)=n f(x/n)
 \qquad(x\in D_{\tau_n}(M_n(\C))).
\]
This is a bijection of \(D_{\tau_n}\) onto itself, and
\[
 \dT(\widehat f(x),\widehat f(y))
 =\dT(f(x/n),f(y/n))
 =\dT(x/n,y/n)=\dT(x,y).
\]
The algebra \(M_n(\C)\) is a finite factor different from
\(\C\), since \(n\ge2\). Theorem~\ref{thm:finite} therefore
applies to \(\widehat f\).
Its homogeneous extension is the restriction of a Jordan
\(*\)-automorphism \(J\) of \(M_n(\C)\). For \(A>0\),
\[
 \begin{aligned}
 J(A)
 &=\tau_n(A)\widehat f\bigl(A/\tau_n(A)\bigr)\\
 &=n\tau_n(A)f\!\left(\frac{A}{n\tau_n(A)}\right)\\
 &=(\operatorname{Tr}A)
       f\!\left(\frac{A}{\operatorname{Tr}A}\right).
 \end{aligned}
\]
Thus \eqref{eq:matrix-extension} defines \(F=J|_{\mathcal P_n}\).
It is a surjective Thompson isometry of the cone.
If \(A\in\mathcal D_n\), then \(\operatorname{Tr}A=1\),
so \(F(A)=f(A)\).

For uniqueness, let \(E:\mathcal P_n\to\mathcal P_n\) be
any distance-preserving extension of \(f\), and put
\[
 \widehat E(A)=nE(A/n)\qquad(A\in\mathcal P_n).
\]
Common scalar multiplication on the input and output gives
\[
 \dT(\widehat E(A),\widehat E(B))
 =\dT(E(A/n),E(B/n))=\dT(A,B).
\]
For \(x\in D_{\tau_n}\), we have \(x/n\in\mathcal D_n\),
and therefore \(\widehat E(x)=n f(x/n)=\widehat f(x)\).
Thus \(\widehat E\) is a distance-preserving cone extension
of \(\widehat f\).
The uniqueness assertion of Theorem~\ref{thm:finite}, which
does not assume surjectivity of a competing extension, gives
\(\widehat E(A)=J(A)\) for every \(A>0\).
Applying this at \(A=nB\) yields
\[
 nE(B)=J(nB)=nJ(B),\qquad E(B)=J(B)=F(B).
\]
This uses linearity of \(J\), not homogeneity or surjectivity
of \(E\).

We next identify the standard form of \(J\).
The classical algebraic classification of complex linear
Jordan automorphisms of \(M_n(\C)\), valid also for \(n=2\),
gives an invertible matrix \(S\) such that either
\[
 J(A)=SAS^{-1}\quad\hbox{for all }A,
 \qquad\hbox{or}\qquad
 J(A)=SA^{\mathrm T}S^{-1}\quad\hbox{for all }A.
\]
See the introductory discussion in \cite[p.~125]{Semrl}.
We use this classification of Jordan automorphisms, not that
paper's characterization of nonlinear preserving maps,
whose main theorem assumes \(n\ge3\).
In either form, put \(B=A\) or \(B=A^{\mathrm T}\),
respectively. Since transposition commutes with the adjoint,
the identity \(J(A^*)=J(A)^*\) gives
\[
 SB^*S^{-1}=(S^{-1})^*B^*S^*.
\]
Multiplying on the left by \(S^*\) and on the right by \(S\)
shows that
\[
 S^*S\,B^*=B^*S^*S.
\]
As \(A\) ranges over all matrices, so does \(B^*\).
Thus \(S^*S\) is central in \(M_n(\C)\), whose center is
\(\C I\). It follows that \(S^*S=cI\) for some \(c>0\);
strict positivity follows from invertibility of \(S\).
Set \(U=c^{-1/2}S\). Then \(U^*U=I\), and since \(U\)
is a square invertible matrix, also \(UU^*=I\).
The scalar factor cancels in conjugation, so the two formulas
become exactly \eqref{eq:matrix-standard}.

Conversely, unitary conjugation and transposition are complex
linear order bijections preserving positive invertibility.
Their inverses have the same properties.
They also preserve the ordinary matrix trace:
\[
 \operatorname{Tr}(UAU^*)=\operatorname{Tr}A,\qquad
 \operatorname{Tr}(UA^{\mathrm T}U^*)
 =\operatorname{Tr}(A^{\mathrm T})=\operatorname{Tr}A.
\]
For either map \(L\) in \eqref{eq:matrix-standard},
linearity and its order-preserving inverse give
\[
 A\le\lambda B
 \quad\Longleftrightarrow\quad
 L(A)\le\lambda L(B)\qquad(\lambda>0).
\]
Hence both directed gauges and the Thompson distance are
preserved. Trace preservation sends \(\mathcal D_n\) into
itself, and applying it to the inverse proves surjectivity
on that slice.

Finally, unitality and linearity of \(J\) give
\[
 f(I/n)=J(I/n)=I/n.
\]
The restriction of \(J\) to
\(\{\rho\ge0:\operatorname{Tr}\rho=1\}\) is a well-defined
affine extension of \(f\), since \(J\) is positive, linear
and preserves the ordinary trace.
It is a bijection with positive inverse.
The norm-continuous uniqueness of this boundary extension
also follows from the approximation in Remark~\ref{rem:boundary}.
In the present normalization, it is explicitly
\[
 \rho_\varepsilon
 =\frac{\rho+\varepsilon I}{1+n\varepsilon}
 \in\mathcal D_n,\qquad
 \rho_\varepsilon-\rho
 =\frac{\varepsilon(I-n\rho)}{1+n\varepsilon}
 \longrightarrow0
\]
in norm. Thus any norm-continuous extension agreeing with
\(f\) has value
\(\lim_{\varepsilon\downarrow0}f(\rho_\varepsilon)=J(\rho)\)
at every such \(\rho\).
\end{proof}

\subsection{A state-preserving nonunital example}
\begin{proposition}\label{prop:nonunital}
There is a faithful normal state \(\varphi\) on an infinite-dimensional
\(\BH\) and a surjective Thompson isometry of \(D_\varphi\) whose
unique extension does not fix \(I\).
\end{proposition}
\begin{proof}
Take \(H=\ell^2(\mathbb N)\), where \(\mathbb N=\{1,2,\ldots\}\),
and let \((e_n)\) be its standard orthonormal basis.
Define \(R\in B(H)\) by
\[
 Re_n=2^{-n}e_n\qquad(n\ge1).
\]
This is a bounded positive operator. All its eigenvalues
are strictly positive, so \(\ker R=\{0\}\).
Moreover,
\[
 \Tr R=\sum_{n=1}^{\infty}2^{-n}=1,
\]
so \(R\) is trace class.
The functional
\[
 \varphi(x)=\Tr(Rx)
 =\sum_{n=1}^{\infty}2^{-n}\langle xe_n,e_n\rangle
 \qquad(x\in B(H))
\]
is well defined: the series converges absolutely, with sum
of absolute values at most \(\norm x\).
It is linear and positive, and \(\varphi(I)=1\).

We check faithfulness and normality explicitly.
If \(a\ge0\) and \(\varphi(a)=0\), every nonnegative term
in its series is zero. Thus
\(\norm{a^{1/2}e_n}^2=\langle ae_n,e_n\rangle=0\)
for every \(n\). Boundedness of \(a^{1/2}\) and density
of the span of the basis give \(a^{1/2}=0\), hence \(a=0\).
If \(0\le a_i\uparrow a\) is a bounded increasing net,
the monotone convergence theorem for operators gives
\(\langle a_i e_n,e_n\rangle\uparrow\langle ae_n,e_n\rangle\)
for each \(n\).
For a fixed finite set of indices these convergences hold
simultaneously beyond one net index, and the remaining tail
in the difference is bounded uniformly in \(i\) by
\[
 \sum_{n>N}2^{-n}\langle(a-a_i)e_n,e_n\rangle
 \le\norm a\sum_{n>N}2^{-n}.
\]
Choosing \(N\) first and then the net index proves
\(\varphi(a_i)\uparrow\varphi(a)\).
Thus \(\varphi\) is a faithful normal state.

For \(\xi=\sum_n\xi_ne_n\), define
\[
 T\xi=2^{-1/2}\xi_2e_1+\sqrt2\,\xi_1e_2
       +\sum_{n\ge3}\xi_ne_n.
\]
Then
\[
 \norm{T\xi}^2
 =\tfrac12|\xi_2|^2+2|\xi_1|^2+\sum_{n\ge3}|\xi_n|^2
 \le2\norm\xi^2.
\]
Hence \(T\) is bounded. Its values on the basis are
\[
 Te_1=\sqrt2\,e_2,\qquad Te_2=2^{-1/2}e_1,\qquad
 Te_n=e_n\quad(n\ge3).
\]
These formulas give \(T^2=I\), first on the basis and then
on \(H\) by continuity. Thus \(T\) is invertible and
\(T^{-1}=T\).
Its adjoint satisfies
\[
 T^*e_1=2^{-1/2}e_2,\qquad T^*e_2=\sqrt2\,e_1,\qquad
 T^*e_n=e_n\quad(n\ge3).
\]
Consequently
\[
 \begin{aligned}
 T^*RT e_1&=T^*R(\sqrt2\,e_2)=\tfrac12e_1=Re_1,\\
 T^*RT e_2&=T^*R(2^{-1/2}e_1)=\tfrac14e_2=Re_2,\\
 T^*RT e_n&=2^{-n}e_n=Re_n\qquad(n\ge3).
 \end{aligned}
\]
All operators are bounded, so equality on the basis proves
\(T^*RT=R\) on \(H\).

Define \(F(x)=TxT^*\) for \(x\in B(H)\).
Since the trace-class operators form a two-sided ideal,
\(RTx\) is trace class. Cyclicity of the trace for a
trace-class operator and a bounded operator therefore gives
\[
 \varphi(F(x))
 =\Tr(RTxT^*)=\Tr(T^*RTx)=\Tr(Rx)=\varphi(x)
 \qquad(x\in B(H)).
\]
This proves state preservation on the whole algebra.

Congruence by \(T\) is a complex linear order isomorphism
with inverse \(x\mapsto T^{-1}x(T^{-1})^*\).
It maps the positive invertible cone onto itself; for \(a>0\),
\[
 (TaT^*)^{-1}=(T^*)^{-1}a^{-1}T^{-1}.
\]
For \(a,c>0\) and \(\lambda>0\), applying the two inverse
congruences gives
\[
 a\le\lambda c
 \quad\Longleftrightarrow\quad
 TaT^*\le\lambda TcT^*.
\]
Thus \(F\) preserves both directed gauges and the Thompson
distance on the whole cone, and is surjective there.
In this example \(T^{-1}=T\), so its inverse is \(F\) itself.

Let \(f=F|_{D_\varphi}\).
For \(a\in D_\varphi\), positivity and invertibility of
\(F(a)\), together with \(\varphi(F(a))=\varphi(a)=1\),
show that \(f(a)\in D_\varphi\).
If \(c\in D_\varphi\), then \(a=F(c)\) also belongs to
\(D_\varphi\), and \(f(a)=F^2(c)=c\).
Hence \(f\) is a surjective Thompson isometry of the slice.

The Hilbert space is separable and infinite dimensional,
and the state just constructed is faithful and normal.
Theorem~\ref{thm:bh} therefore applies to this \(f\).
Its homogeneous extension is exactly the map already
constructed, since
\[
 \varphi(a)f\!\left(\frac{a}{\varphi(a)}\right)
 =\varphi(a)T\frac{a}{\varphi(a)}T^*=TaT^*
 \qquad(a>0).
\]
The theorem proves that \(F\) is the only distance-preserving
cone extension of \(f\), even without a surjectivity
assumption on a competing extension.

Finally,
\[
 TT^*e_1=\tfrac12e_1,\qquad TT^*e_2=2e_2,\qquad
 TT^*e_n=e_n\quad(n\ge3).
\]
Thus
\[
 F(I)=TT^*=\operatorname{diag}(\tfrac12,2,1,1,\ldots)\ne I.
\]
There is no conflict with state preservation: directly,
\[
 \varphi(TT^*)=\tfrac12\cdot\tfrac12
               +\tfrac14\cdot2+\sum_{n\ge3}2^{-n}
 =\tfrac14+\tfrac12+\tfrac14=1.
\]
In particular, \(I\in D_\varphi\) but \(f(I)=F(I)\ne I\).
By Lemma~\ref{lem:jordan-normal}, a Jordan
\(*\)-automorphism is unital. Therefore this \(F\) is not
the restriction of a Jordan \(*\)-automorphism.
\end{proof}

\subsection{Finite factors with bounded invertible densities}
\begin{corollary}\label{cor:weighted-finite}
Let \(\M,\N,\tau,\sigma\) be as in Theorem~\ref{thm:finite}.
Let \(w\in\M_+^\circ\) and \(v\in\N_+^\circ\), with
\(\tau(w)=\sigma(v)=1\), and define
\(\varphi(x)=\tau(wx)\) and \(\psi(y)=\sigma(vy)\).
Every surjective Thompson isometry
\(f:D_\varphi(\M)\to D_\psi(\N)\) has the form
\[
 f(x)=v^{-1/2}J(w^{1/2}xw^{1/2})v^{-1/2}
 \qquad(x\in D_\varphi(\M))
\]
for a unique Jordan \(*\)-isomorphism \(J:\M\to\N\).
Conversely, every such \(J\) gives a surjective Thompson
isometry of these slices. The same formula on the cone gives
the unique distance-preserving extension, with no surjectivity
assumption on a competing extension.
\end{corollary}
\begin{proof}
Define \(C_w(x)=w^{1/2}xw^{1/2}\) and
\(C_v(y)=v^{1/2}yv^{1/2}\). These congruences are order
isomorphisms of the respective algebras and map the respective
positive invertible cones onto themselves. Lemma~\ref{lem:metric}
gives preservation of the Thompson distance. Traciality gives
\[
 \tau(C_w(x))=\varphi(x),\qquad
 \sigma(C_v(y))=\psi(y).
\]
In particular, \(\varphi,\psi\) are faithful normal states:
the congruences preserve nonzero positive elements and, as order
isomorphisms, preserve suprema of bounded increasing nets. Normalization
follows from \(\tau(w)=\sigma(v)=1\).

Thus \(C_w\) carries \(D_\varphi(\M)\) onto \(D_\tau(\M)\),
and \(C_v\) carries \(D_\psi(\N)\) onto \(D_\sigma(\N)\).
The map \(g=C_v\circ f\circ C_w^{-1}\) is a surjective
Thompson isometry of the trace slices. By Theorem~\ref{thm:finite},
it extends uniquely to the cone by a Jordan \(*\)-isomorphism \(J\).
Conjugating back gives the asserted formula. If \(E\) is any
distance-preserving cone extension of \(f\), then
\(C_v\circ E\circ C_w^{-1}\) is a distance-preserving cone
extension of \(g\). The same theorem gives
\(C_v\circ E\circ C_w^{-1}=J\) on the cone. Hence \(E\) is
unique, and the complex spanning property of the cone gives
uniqueness of \(J\) on the algebra.

Conversely, a Jordan \(*\)-isomorphism \(J:\M\to\N\)
preserves the normalized traces by Lemma~\ref{lem:jordan-trace}.
It is a unital order isomorphism by Lemma~\ref{lem:jordan-normal},
so it maps the positive invertible cones onto one another and
preserves the directed gauges. It therefore carries
\(D_\tau(\M)\) onto \(D_\sigma(\N)\) isometrically.
Composing with \(C_w\) and \(C_v^{-1}\) gives the claimed isometry.
\end{proof}

\end{document}